\documentclass[11pt]{article}
\usepackage{amsmath,wasysym}
\usepackage{amsthm}
\usepackage{amssymb,amsfonts}
\usepackage{hyperref}
\usepackage{latexsym}
\usepackage{todonotes}
\usepackage{nicefrac}
\usepackage{epsfig}
\usepackage{stmaryrd}
\usepackage{setspace}
\usepackage{tikz-cd}
\usepackage{enumerate}
\usepackage[all]{xypic}
\usepackage{bbm,ifpdf,tikz,mathtools}
\usepackage{tikz-3dplot}

\usetikzlibrary{decorations.pathreplacing} 

\ifpdf
\usepackage{pdfsync}
\fi
\usetikzlibrary{positioning,matrix,arrows,decorations.pathmorphing}
\usepackage{enumitem}

\usetikzlibrary{positioning,arrows}
\usetikzlibrary{decorations.markings}
\usepackage{caption, subcaption}
\usetikzlibrary{arrows.meta,
                bbox}

\newtheorem{theorem}{Theorem}[section]
\newtheorem{thmx}{Theorem}

\newtheorem{lemma}[theorem]{Lemma}
\newtheorem{proposition}[theorem]{Proposition}
\newtheorem{corollary}[theorem]{Corollary}

\newtheorem{conjecture}[theorem]{Conjecture}

{
\theoremstyle{definition}

\newtheorem*{conjecture*}{Conjecture}
\newtheorem{example}[theorem]{Example}

\newtheorem{remark}[theorem]{Remark}
}

\newcommand{\excise}[1]{}

\newcommand{\Proj}{\operatorname{Proj}}

\newcommand{\Reg}{\operatorname{Reg}}

\newcommand{\im}{\operatorname{im}}

\newcommand{\id}{\operatorname{id}}

\newcommand{\codim}{\operatorname{codim}}
\renewcommand{\dim}{\operatorname{dim}}

\newcommand{\Sym}{\operatorname{Sym}}
\newcommand{\rk}{\operatorname{rk}}

\renewcommand{\and}{\qquad\text{and}\qquad}

\newcommand{\Res}{\operatorname{Res}}

\renewcommand{\P}{\mathbb{P}}
\renewcommand{\O}{\mathcal{O}}

\newcommand{\Z}{\mathbb{Z}}
\newcommand{\Q}{\mathbb{Q}}

\newcommand{\R}{\mathbb{R}}
\newcommand{\C}{\mathbb{C}}

\newcommand{\cI}{\mathcal{I}}

\renewcommand{\a}{\alpha}
\renewcommand{\b}{\beta}
\newcommand{\cA}{\mathcal{A}}
\newcommand{\cB}{\mathcal{B}}
\newcommand{\la}{\lambda}

\newcommand{\Conf}{\operatorname{Conf}}

\newcommand{\Aut}{\operatorname{Aut}}

\newcommand{\F}{\mathbb{F}}
\newcommand{\OS}{\operatorname{OS}}
\newcommand{\AOT}{\operatorname{AOT}}
\newcommand{\OT}{\operatorname{OT}}

\newcommand{\IZ}{\operatorname{IZ}}
\newcommand{\W}{\operatorname{W}}
\newcommand{\adj}{\operatorname{adj}}

\newcommand{\wtf}{w_{\,T\!,f}}
\newcommand{\etfi}{\eta_{\,T\!,f,i}}

\newcommand{\Gm}{\mathbb{G}_m}
\newcommand{\OTbar}{\overline{\operatorname{OT}}}
\newcommand{\OSbar}{\overline{\operatorname{OS}}}
\newcommand{\cT}{\mathcal{T}}
\newcommand{\Omegabar}{\overline{\Omega}}
\newcommand{\beq}{\begin{eqnarray*}}
\newcommand{\eeq}{\end{eqnarray*}}

\newcommand{\nicktodo}{\todo[inline,color=green!20]}
\newcommand{\colintodo}{\todo[inline,color=red!20]}

\begin{document}
\spacing{1.2}
\noindent{\Large\bf Whitehouse representations and canonical forms}\\

\noindent{\bf Colin Crowley}\footnote{Supported by NSF grant DMS-2039316.}\\
Department of Mathematics, University of Western Ontario, London, ON
\vspace{.1in}

\noindent{\bf Nicholas Proudfoot}\footnote{Supported by NSF grants DMS-1954050, DMS-2053243, and DMS-2344861.}\\
Department of Mathematics, University of Oregon, Eugene, OR\\

{\small
\begin{quote}
\noindent {\em Abstract.} 
We introduce the $\Delta$-algebra of a hyperplane arrangement and prove that it is isomorphic to the dual internal zonotopal algebra.
We refer to the top-degree piece as the Whitehouse representation of the automorphism group of the arrangement, 
as it generalizes the Whitehouse representation
of $S_n$.  We construct inclusions of the Whitehouse representation into both the Orlik--Terao algebra and the Orlik--Solomon algebra.
As an application, we show that the restriction of the Whitehouse representation to the stabilizer of a hyperplane is a permutation representation
with basis given by canonical forms of chambers.  This generalizes the statement that the Whitehouse representation of $S_n$ restricts to
the regular representation of $S_{n-2}$. 
\end{quote} }

\section{Introduction}
The theory of positive geometries lies at the intersection of combinatorics and algebraic geometry, and was invented in order
to understand scattering amplitudes in $\mathcal{N}=4$ super Yang--Mills theory \cite{AHBL,Lam-invitation,RST,Brown-Dupont,Lam-ICM}.
The prototypical example 
of a positive geometry is a full-dimensional projective polytope $P \subset \R \P^d$.  Such a polytope comes equipped
with a meromorphic form $\Omega_P$ on $\C\P^d$, with poles along the bounding hyperplanes, satisfying the recursive
property that the residue at such a hyperplane is the form associated with the corresponding facet.
Given an arrangement of hyperplanes in $\R\P^d$, the canonical forms of the chambers naturally live in the reduced Orlik--Solomon algebra,
which may be identified with the cohomology ring of the complexified complement.

The braid arrangement is an arrangement of $\binom{n}{2}$ hyperplanes in $\R\P^{n-2}$, and the
complexified complement is isomorphic to the moduli space $\mathcal{M}_{0,n+1}$ of $n+1$ distinct points on a smooth curve of genus zero.
Motivated by determinantal formulas, 
Cachazo, Early, Guevara, and Mizera \cite{CEGM} defined the $\Delta$-algebra, which is a finite-dimensional commutative
subalgebra of the tensor product of a symmetric algebra and two exterior algebras.
The authors demonstrate that canonical forms of chambers of the braid arrangement can be expressed in terms of the generators of the $\Delta$-algebra,
which they observe satisfy certain relations that also appear in the cohomology ring of the configuration space of $n$ distinct points on $\operatorname{SU}(2)$ up to
simultaneous translation.

The purpose of this paper is to generalize this story to arbitrary hyperplane arrangements. 
Given an arrangement $\cA$, we define the $\Delta$-algebra $\Delta(\cA)$, and we prove that it is isomorphic to the (dual) internal zonotopal algebra $\IZ(\cA^!)$
(Theorem~\ref{subring}).  This algebra was introduced by Ardila and Postnikov \cite{ArPo, ArPo-correction} and independently by Holtz
and Ron \cite{Zonotopal}, who conjectured a relationship with the theory of box splines that was later proved by Lenz \cite{Lenz}.
In the case of the braid arrangement, it is isomorphic to the cohomology ring of the aforementioned configuration space of points in $\operatorname{SU}(2)$
\cite{CDBHP}.

Let $W(\cA)$ denote the top-degree piece of $\IZ(\cA^!)$.  We refer to this as the Whitehouse representation of the automorphism group of $\cA$, 
as it specializes to the Whitehouse representation of $S_n$ in the case of the braid arrangement \cite{Berget-complex-reflection,EarlyReiner}.  
Using the isomorphism between $\IZ(\cA^!)$ and $\Delta(\cA)$,
we construct an embedding of $W(\cA)$ into the Orlik--Terao algebra $\OT(\cA)$, which is the algebra of rational functions generated by the reciprocals
of the defining linear forms.  This embedding depends {\em a priori} on certain choices, but we prove that it is in fact independent of those choices
(Theorem~\ref{CB}), generalizing an observation in \cite{CEGM} in the case of the braid arrangement.
We also define an embedding of $W(\cA)$ into the reduced Orlik--Solomon algebra that depends on a choice of hyperplane,
and we identify the image with a certain subspace studied by Pfister \cite{Pfister} (Theorem \ref{image}).  

If $\cA$ is defined over the real numbers,
then the image is spanned by the canonical forms of the chambers that do not touch the chosen hyperplane (Proposition \ref{canonical basis}).
In particular, we use this to prove that the restriction of $W(\cA)$ to the stabilizer of a hyperplane is a permutation
representation (Corollary \ref{permutation}).  This generalizes the known fact that the restriction of the Whitehouse representation of $S_n$
to $S_{n-2}$ is isomorphic to the regular representation.

\subsection{Linear spaces}
Fix a field $\F\subset\C$.
Following the terminology of \cite{CPII}, we define a {\bf linear space} to be a triple $\cA = (E,V,L)$, 
where $E$ is a finite set, $V = \bigoplus_{e\in E} V_e$ is a vector space over $\F$
equipped with a decomposition into lines indexed by $E$, and $L\subset V$ is a linear subspace.
Given a linear space $\cA$, we define the {\bf Gale dual} $\cA^! = (E,V^*,L^\perp)$.
An {\bf automorphism} of $\cA$ is a linear automorphism of $V$ that preserves the decomposition into lines
(possibly permuting the lines) and takes $L$ to itself.  Note that we have a canonical isomorphism $\Aut(\cA)\cong\Aut(\cA^!)$.

\begin{remark}
We say that $e\in E$ is a {\bf loop} of $\cA$ if the projection from $L$ to $V_e$ is zero.
Given a loopless linear space $\cA$, we can define a multiset $\{H_e\mid e\in E\}$ of hyperplanes in $L$ that intersect only at the origin by taking $H_e$ to be the kernel of the projection to $V_e$.  Conversely, given such a multiset, we can define
a loopless linear space by defining $V_e := L/H_e$.
If $\cA$ is loopless, then $\Aut(\cA)$ may be identified with the group of pairs $(\sigma,\tau)$,
where $\sigma$ is a linear automorphism of $L$ and $\tau$ is a permutation of $E$ such that $\sigma(H_e)=H_{\tau(e)}$
for all $e\in E$.
The main reason that we insist on working with linear spaces
rather than hyperplane arrangements is that looplessness is not preserved by Gale duality.  A loop of $\cA^!$ is called a {\bf coloop} of $\cA$.
\end{remark}

\begin{example}\label{graphs}
Let $\Gamma$ be a graph with edge set $E$.  We define $$\cA_\Gamma^! := (E, C_1(\Gamma;\Q), H_1(\Gamma;\Q)),$$
and we define $\cA_\Gamma$ to be the Gale dual of $\cA_\Gamma^!$.  Then the loops of $\cA_\Gamma$ are the loops of $\Gamma$,
and the hyperplane arrangement coming from the linear space of a loopless graph
is the usual one associated with a graph.
The automorphism group $\Aut(\cA_\Gamma)$ contains the semidirect product of $\Aut(\Gamma)$ with $\Gm^c$,
where $c$ is the number of biconnected components of $\Gamma$.
This containment need not be an isomorphism; for example, if $\Gamma$ is an $n$-cycle, then $\Aut(\cA_\Gamma)\cong S_n\times \Gm$.
\end{example}

\subsection{IZ, OT, and \boldmath{$\Delta$}}
For any $\a\in L$, let $m(\a)$ be the number of nonzero coordinates of $\a$.
The {\bf internal zonotopal algebra} is defined as follows: 
$$\IZ(\cA) := \Sym L / \langle \a^{m(\a)-1}\mid 0\neq \a\in L\rangle.\footnote{It is sufficient
to mod out by $\a^{m(\a)-1}$ for finitely many elements $\a\in L$, one for each cocircuit of the matroid associated with $\cA$ \cite[Lemma 1]{ArPo-correction}.}$$
Note that $\IZ(\cA) = 0$ if and only if there exists an element $\a\in L$ with $m(\a)=1$,
which happens if and only if $\cA^!$ has a loop.

\begin{example}\label{graphical configuration space}
If $\Gamma$ is a connected graph, then $\IZ(\cA_\Gamma^!)$ is isomorphic to the cohomology
ring of the space $\Conf(\Gamma, \operatorname{SU}(2))/SU(2)$, where $\Conf(\Gamma, \operatorname{SU}(2))$ is the space of maps
from the vertex set of $\Gamma$ to $\operatorname{SU}(2)$ such that adjacent vertices are sent to distinct points, and $\operatorname{SU}(2)$
acts via left translation \cite[Theorem 1.9]{CDBHP}.
\end{example}

Assume from now on that $\cA$ is loopless (but $\cA^!$ may have loops).
For each element $e\in E$, choose a nonzero element $w_e\in V_e^*$,
and let $\chi_e\in L^*$ be the pullback of $w_e$ to $L$. 
The {\bf Orlik--Terao algebra} $\OT(\cA)$ is defined to be the $\F$-subalgebra of rational functions on $L$ generated by
the reciprocals $\{\chi_e^{-1}\mid e\in E\}$.  
The Orlik--Terao algebra is graded, with $\deg\chi_e^{-1}=-1$, but we will follow the standard convention of writing $\OT^i(\cA)$ to denote the piece in degree $-i$.

Consider the exterior algebra $\Lambda(\cA) := \wedge^* L^*$.  For each element $\chi\in L^*$, we will denote the corresponding element of $\Lambda^1(\cA)$ by $d\chi$.  We define a graded $\F$-algebra homomorphism $$\xi_\cA:\F[w_e\mid e\in E] = \Sym V^*\to \OT(\cA)\otimes \Lambda(\cA)\otimes \Lambda(\cA)$$
by the formula $$\xi_\cA(w_e) := \chi_e^{-1}\otimes d\chi_e \otimes d\chi_e.$$
Note that this homomorphism does not depend on the choices of elements $\{w_e\mid e\in E\}$, as scaling $w_e$
has the effect of scaling both $\chi_e$ and $d\chi_e$.  

We define the {\bf \boldmath{$\Delta$}-algebra}
$$\Delta(\cA) := \xi_\cA(\Sym L^\perp) \subset \OT(\cA)\otimes \Lambda(\cA)\otimes \Lambda(\cA)$$ 
to be the image of the restriction of $\xi_\cA$ to $\Sym L^\perp$.
The algebra $\Delta(\cA_{K_n})$ appears in \cite[Section 2.3]{CEGM}, where it is simply called ``the $\Delta$-algebra'',
and the authors observe that the restriction of $\xi_\cA$ descends from $\Sym L^\perp$ to $\IZ(\cA^!)$.
Our first theorem extends this result to arbitrary arrangements and proves that it is an isomorphism.

\begin{thmx}\label{subring}
The restriction of $\xi_\cA$ to $\Sym L^\perp\subset \Sym V^*$ descends to an isomorphism
$$\xi_\cA:\IZ(\cA^!)\to \Delta(\cA).$$
\end{thmx}

\begin{remark}
If $\Gamma\subset K_n$ is a simple graph on $n$ vertices, then we have natural algebra inclusions
$\IZ(\cA_\Gamma^!)\subset\IZ(\cA_{K_n}^!)$ and $\Delta(\cA_\Gamma)\subset\Delta(\cA_{K_n})$,
and $\xi_{\cA_\Gamma}$ is simply the restriction of $\xi_{\cA_{K_n}}$.  See Diagram~\eqref{deletion diagram}
for a generalization of this statement to arbitrary deletions.
\end{remark}

\excise{
\end{remark}
\colintodo{I think there may be a relationship. We don't need to include 
  this in the paper, but let me write my thought down here.
  \medskip

  The top graded peice of 
$\OTbar(\mathcal{A})$ is isomorphic (via local cohomology stuff) to the top 
cohomology of the line bundle $-\beta$ on the wonderful of 
$\mathcal{A}$. The Serre dual of $-\beta$ is the log-canonical bundle of 
the wonderful of $\mathcal{A}$ twisted by $-\alpha$. Therefore, our 
previous theorem should give a map from the top piece of 
$IZ(\mathcal{A}^!)$ to sections of log canonical tensor $-\alpha$. If we 
tensor with a section of $\alpha$ (i.e. multiply by a linear form), then 
we should get a log form (i.e. an element of the top piece of 
$\OSbar(\mathcal{A})$). I strongly suspect that this is our map.}
\nicktodo{Maybe we can say something brief here and something more substantial in Section \ref{sec:image}?}
}

\subsection{The Whitehouse representation}
Let $\cA = (E,V,L)$ be a linear space, and let $r=\dim L$.  
We assume for the remainder of the introduction that $r>0$, in which case $\IZ^i(\cA^!) = 0$ for all $i\geq r$, 
and $\IZ^{r-1}(\cA^!)$ is a vector space of dimension equal
to Crapo's $\beta$-invariant $\beta(\cA)$.  In particular, $\IZ^{r-1}(\cA^!) = 0$ if and only if
$\cA$ decomposes nontrivially as a direct sum.
Let $$\W(\cA) := \IZ^{r-1}(\cA^!).$$  Berget \cite[Theorem 8.5]{Berget-complex-reflection}
proved that $\W(\cA_{K_n})$ is isomorphic to the Whitehouse representation of $S_n = \Aut(K_n)$ \cite{Whitehouse}, thus we call
$\W(\cA)$ the {\bf Whitehouse representation} of $\Aut(\cA)$.

Let $\det(\cA) := \Lambda^r(\cA) = \wedge^r L^*$.
For any nonzero elements $\mu,\nu\in L^*$ and any $\sigma\in \W(\cA)$, let
$$\varphi_{\mu,\nu}(\sigma) := \left(\mu^{-1}\nu^{-1}\otimes d\mu \otimes d\nu\right) \cdot \xi_\cA(\sigma).$$
{\em A priori}, this is an element of $\F(L)\otimes \det(\cA) \otimes \det(\cA)$, where $\F(L)$ is the function field of $L$.
The following Theorem generalizes \cite[Equation (2.11)]{CEGM}, where a version of the statement was observed for $\cA_{K_n}$.

\begin{thmx}\label{CB}
The element $\varphi_{\mu,\nu}(\sigma)$ does not depend on $\mu$ and $\nu$, and lies in  
$\OT^{r+1}(\cA)~\otimes~\det(\cA)~\otimes~\det(\cA)$.
We therefore have an $\Aut(\cA)$-equivariant
map $$\varphi_\cA:\W(\cA)\to \OT^{r+1}(\cA)\otimes \det(\cA) \otimes \det(\cA).$$
Furthermore, this map is injective.
\end{thmx}

\begin{example}\label{K23-brief}
We briefly summarize an example that will be treated in detail in Example \ref{K23}.
Consider the complete bipartite graph $K_{2,3}$.  This graph has six edges, and the corresponding linear forms satisfy the relations
$$\chi_1 + \chi_2 = \chi_3+\chi_4 = \chi_5 + \chi_6.$$
This graph is series-parallel, which implies that $\dim W(\cA) = \beta(\cA_{K_{2,3}}) = 1$.
If $\omega$ is a nonzero element of $\det(\cA)$,
we show that the image of $\varphi_\cA$ is spanned by
$$\frac{\chi_1+\chi_2}{\chi_1\chi_2\chi_3\chi_4\chi_5\chi_6}\otimes\omega\otimes\omega
\;\;=\;\; \frac{\chi_3+\chi_4}{\chi_1\chi_2\chi_3\chi_4\chi_5\chi_6}\otimes\omega\otimes\omega
\;\;=\;\; \frac{\chi_5+\chi_6}{\chi_1\chi_2\chi_3\chi_4\chi_5\chi_6}\otimes\omega\otimes\omega.$$
\end{example}

\subsection{The Orlik--Solomon algebra}
We assume in this section that $E$ is nonempty.  Let $$u_e := \chi_e^{-1}\otimes d\chi_e \in \OT(\cA)\otimes \Lambda(\cA).$$
We define the {\bf Orlik--Solomon algebra} to be the $\F$-subalgebra
$$\OS(\cA)\subset \OT(\cA)\otimes \Lambda(\cA)$$
generated by the elements $\{u_e\mid e\in E\}$.  
There is a unique derivation $\partial_\cA:\OS(\cA)\to\OS(\cA)$ with the property that $\partial_\cA(u_e) = 1$
for all $e\in E$, and the complex $(\OS(\cA),\partial_\cA)$ is exact.
The {\bf reduced Orlik--Solomon algebra} is defined to be the subalgebra  
$$\OSbar(\cA) := \im(\partial_\cA) = \ker(\partial_\cA) \subset\OS(\cA).$$
If we fix an element $e\in E$ and define $v_f := u_f - u_e$ for all $f\in E\setminus \{e\}$, then $\OSbar(\cA)$
is equal to the subalgebra of $\OS(\cA)$ generated by $\{v_f\mid f\in E\setminus \{e\}\}$.

\begin{remark}\label{cohomology}
These algebras have cohomological interpretations.
The algebra $\OS(\cA)$ is isomorphic
to the cohomology (with coefficients in $\F$) of the complexified complement of the hyperplane arrangement $\{H_e\mid e\in E\}$ inside of $L$ \cite{Brieskorn,OS}.
The subalgebra $\OSbar(\cA)$ is isomorphic to the cohomology of the complexified complement
of $\{\mathbb{P}(H_e)\mid e\in E\}$ inside of $\mathbb{P}(L)$, and the inclusion of $\OSbar(\cA)$ into $\OS(\cA)$
is induced by pulling back along the quotient map.
Once we have fixed an element $e\in E$, we may identify the complement of the projective arrangement
with the complement of an affine arrangement in the affine space $L_e := \mathbb{P}(L)\setminus\mathbb{P}(H_e)$, with affine hyperplanes 
$K_f := \mathbb{P}(H_f)\cap L_e$ for each $f\in E\setminus \{e\}$.  Under this identification, $v_f$ is the pullback of a generator of the cohomology
of the complexification of $L_e\setminus K_f$.
\end{remark}

\begin{remark}\label{combine}
For all $e\in E$, we have $$\xi_\cA(w_e) = \chi_e^{-1} \otimes d\chi_e\otimes d\chi_e
= u_e \otimes d\chi_e \in \OS^1(\cA) \otimes\Lambda^1(\cA) \subset \left(\OT^1(\cA)\otimes \Lambda^1(\cA)\right)\otimes\Lambda^1(\cA).$$
Thus we can regard $\xi_\cA:\Sym V^*\to \OT(\cA) \otimes \Lambda(\cA)\otimes\Lambda(\cA)$ as taking values in $\OS(\cA)\otimes\Lambda(\cA)$.
\end{remark}

Fix $e\in E$.
Given $\sigma\in \W(\cA)$, choose a lift $\tilde\sigma\in \Sym^{r-1}L^\perp$.  Then we have
$$\chi_e\varphi_\cA(\sigma) = \chi_e\varphi_{\chi_e,\chi_e}(\sigma)
= \left(\chi_e^{-1} \otimes d\chi_e\otimes d\chi_e\right)\xi_\cA(\sigma) = \xi_\cA(w_e\tilde\sigma)\in \OS^r(\cA)\otimes\det(\cA),$$
where the inclusion at the end is understood using Remark \ref{combine}.
Composing with $\partial_\cA$ in the first factor, we obtain a map
\begin{align*}
  \psi_{\cA,e}:\W(\cA)\otimes V_e^* &\longrightarrow\OSbar^{r-1}(\cA)\otimes\det(\cA)\\ 
  \sigma\otimes w_e &\mapsto (\partial_\cA\otimes\id_{\det{\cA}})(\chi_e\varphi_\cA(\sigma)).
\end{align*}
Note that the inclusion of the factor $V_e^*$ in the source ensures that this map does not depend on the choice of generator $w_e\in V_e^*$.
Since $\varphi_\cA$ is injective (Theorem \ref{CB}), multiplication of a rational function by $\chi_e$ is injective,
and $\partial_\cA:\OS^r(\cA)\to\OSbar^{r-1}(\cA)$ is an isomorphism, the map $\psi_{\cA,e}$ is also injective.
Our next theorem will give two characterizations of the image of $\psi_{\cA,e}$, one algebraic and the other geometric.

Let $M_\cA$ be the matroid associated with $\cA$, and let 
$\cI_e$ (respectively $\cB_e$) denote the collection of independent sets (respectively bases) for the contraction $M_\cA/e$.
In geometric terms, a set $\{s_1,\ldots,s_k\}$ is in $\cI_e$ if and only if $K_{s_1}\cap\cdots \cap K_{s_k}$ is nonempty of codimension $k$.
Then $\OSbar(\cA)$ is spanned by squarefree monomials in the $v$-variables indexed by elements of $\cI_e$,
and there is a differential $\partial_e:\OSbar(\cA)\to\OSbar(\cA)$
characterized by the property that, if $\{s_1,\ldots,s_k\}\in\cI_e$, 
then $$\partial_e\left(v_{s_1}\cdots v_{s_k}\right) = \sum_{i=1}^k(-1)^{i+1}v_{s_1}\cdots\widehat{v_{s_i}}\cdots v_{s_k}.$$
Note that $\partial_e$ is typically {\em not} a derivation (that is, it does not satisfy the Leibniz rule, because the formula
above only holds for sets in $\cI_e$), but it has the property that $\partial_e^2 = 0$ \cite[Lemma 2.10]{Pfister}.

Consider the {\bf wonderful variety} $X_\cA$, which is 
obtained by blowing up $\P(L)$ first at the 0-dimensional intersections of hyperplanes, then at the proper transforms of the 1-dimensional
intersections of hyperplanes, and so on \cite{deconciniWonderfulModelsSubspace1995}.
In particular, we have a map $\pi_\cA: X_\cA\to \P(L)$.
Given a nonempty proper flat $F \subset E$, we write $$H_F := \bigcap_{e\in F} H_e\subset L,$$
and we write $D_{\cA,F} \subseteq X_\cA$ to denote the closure in $X_\cA$ of the preimage of the locus
$$\P(H_F)\setminus\bigcup_{F\subsetneq G\subsetneq E} \P(H_G).$$
Given an element $\rho\in\OSbar^{r-1}(\cA)$, the pullback $\pi_\cA^*\rho$ is a meromorphic form with poles
only at the divisors $\{D_{\cA,F}\}$.  We say that $\rho$ is {\bf regular at infinity} if the pullback has no poles at $D_{\cA,F}$
for any flat $F$ containing $e$, and we denote the space of such elements by $\Reg_e(\cA)$.

\begin{thmx}\label{image}
We have the following equalities of subspaces of $\OSbar^{r-1}(\cA)\otimes\det(\cA)$:
$$\ker(\partial_e)\otimes \det(\cA) = \im(\psi_{\cA,e}) = \Reg_e(\cA) \otimes\det(\cA).$$
\end{thmx}

\begin{remark}\label{Pfister}
The equality $\ker(\partial_e) = \Reg_e(\cA)$ and the fact that $\dim\Reg_e(\cA)=\beta(\cA)$ is proved by Pfister \cite[Theorems 1.2, 1.4, and 1.5]{Pfister},
who calls this vector space the {\bf cohomology at finite distance} of the affine arrangement in $L_e$.  
Our original formulation and proof of Theorem \ref{image} was independent of this work, but, after discovering Pfister's paper,
we found it clarifying to rephrase our 
statements in terms of the operator $\partial_e$.
\end{remark}

\subsection{Canonical forms}\label{sec:canonical}
In this section, we impose the additional assumption that 
$\F\subset\R$.  A chamber of the projective arrangement $\{\mathbb{P}(H_e)\mid e\in E\}$ in $\P(L)$
is called a {\bf projective polytope}.  Fix an element $e\in E$, and
let $\cT^e$ denote the set of projective polytopes
whose closures are disjoint from the projective hyperplane $\P(H_e)$.  If we regard our projective polytopes
as polyhedra in the affine space $L_e$, then $\cT^e$ consists precisely of the bounded ones.

Fix an orientation of $L_e$.  Given an element $P\in\cT^e$, one may define the {\bf reduced canonical form}
$\Omegabar_P\in\OSbar(\cA)$.  This form is roughly characterized by the properties that it has poles only on the hyperplanes that bound $P$
and is compatible with the operation of taking residues \cite[Theorem 2.5]{eurCanonicalFormsOriented2026}.

\begin{proposition}\label{canonical basis}
We have $\Reg_e(\cA) = \F\{\Omegabar_P\mid P\in\cT^e\}$.
\end{proposition}

\begin{proof}
The space $\Reg_e(\cA)$ has dimension $\beta(\cA) = |\cT^e|$ by Theorem \ref{image}, and the reduced canonical forms $\{\Omegabar_P\mid P\in\cT^e\}$
are linearly independent (for example, by \cite[Theorem 5.2]{eurCanonicalFormsOriented2026}), hence it is sufficient to show that $\Omegabar_P\in\Reg_e(\cA)$
for all $P\in\cT^e$.

By \cite[Theorem 1.4]{braunerWondertopes2025}, the closure of $P$ inside of $X_{\cA}$ is a positive geometry 
with canonical form $\pi_\cA^*\overline{\Omega}_P$.  By definition of 
a positive geometry, this implies that $\pi_\cA^*\overline{\Omega}_P$ has poles only at those divisors $D_{\cA,F}$ for which 
$\P(H_F)$ lies on the boundary of $P$.  
Since $P\in \cT^e$, the condition that $\P(H_F)$ lies on the boundary of $P$ implies that $e\notin F$.
\end{proof}

\begin{remark}
Proposition \ref{canonical basis} can also be derived from Remark \ref{Pfister} and \cite[Proposition 3.8]{Pfister}.
\end{remark}

\begin{remark} 
In the special case where $M_\cA$ is a free extension of $M_\cA\setminus e$,
Yuzvinsky proves that $\ker(\partial_e)$ projects isomorphically to Aomoto cohomology \cite[Theorem 6.4(ii)]{YuzBOS}.
By Theorem~\ref{image}, Proposition \ref{canonical basis}, and \cite[Theorem 5.2]{eurCanonicalFormsOriented2026},
the same is true whenever $\cA$ is defined over the real numbers.  It would be interesting to determine
whether this property holds for arbitrary arrangements, or even for arbitrary matroids.
\end{remark}

Let $\Aut_e(\cA)\subset\Aut(\cA)$ be the subgroup of automorphisms that fixes $V_e$ pointwise.
Equivalently, $\Aut_e(\cA)$ is the subgroup that takes $H_e$ to itself (not necessarily pointwise) and acts trivially on the normal line $V_e \cong L/H_e$.
This group acts by signed permutations on the set $\{\Omegabar_P\mid P\in\cT^e\}$,
where an automorphism that takes $P$ to itself takes $\Omegabar_P$ to $\pm\Omegabar_P$ depending
on whether or not it preserves the orientation of $L_e$.

\begin{corollary}\label{permutation}
If $\F\subset\R$, the Whitehouse representation $\W(\cA)$ of $\Aut(\cA)$ restricts to a permutation representation of $\Aut_e(\cA)$.
\end{corollary}

\begin{proof}
By Theorem \ref{image} and Proposition \ref{canonical basis}, we have an $\Aut_e(\cA)$-equivariant isomorphism
$$W(\cA)\cong W(\cA)\otimes V_e^*\overset{\psi_{\cA,e}}{\longrightarrow} \Reg_e(\cA)\otimes\det(\cA) = \F\{\Omegabar_P\mid P\in\cT^e\}\otimes\det(\cA).$$
If $W(\cA)$ is nonzero, then $\cA$ does not decompose as a product, which implies that $\Aut_e(\cA)$ is finite.
Since elements of $\Aut_e(\cA)$ fix $V_e$, they preserve the orientation
of $L_e$ if and only if they act trivially on $\det(\cA)$, therefore $\F\{\Omegabar_P\mid P\in\cT^e\}\otimes\det(\cA)$ is a permutation representation.
\end{proof}

We illustrate Corollary \ref{permutation} with three examples.  Recall that we write $K_f = \P(H_f)\cap L_e$ for all $f\in E\setminus\{e\}$ to denote the affine
hyperplane indexed by $f$ in the affine space $L_e$.

\begin{example}
We have $\Aut(\cA_{K_n}) \cong S_n\times\Gm$, where $S_n$ permutes the vertices of $K_n$.
If $e$ is an edge of $K_n$, then $\Aut_{e}(\cA_{K_n}) \cong S_{n-2}\times S_2$.
The $S_{n-2}$ factor permutes the vertices that are not adjacent to $e$, while the $S_2$ factor
permutes the endpoints of $e$ and also incorporates multiplication by $-1\in\Gm$, so as to fix $V_e$ pointwise.
The restriction of $W(\cA_{K_n})$ to $S_{n-1}$ is isomorphic to the Lie representation $\operatorname{Lie}_{n-1}$,
and the restriction to $S_{n-2}$ is isomorphic to the regular representation \cite[Theorem 1.5]{Whitehouse}.

The following picture illustrates the case $n=4$, drawn projectively with $\P(H_{34})$ at infinity.
We have $\Aut_{34}(\cA_{K_4})\cong S_2\times S_2$, where the first $S_2$ factor swaps the first two indices,
and the second $S_2$ factor swaps the third and fourth indices and applies a global sign.  
Both of these exchange the two triangles, so the restriction of $W(\cA_{K_4})$
to either copy of $S_2$ is the regular representation, while the restriction to the diagonal copy of $S_2$ is trivial.

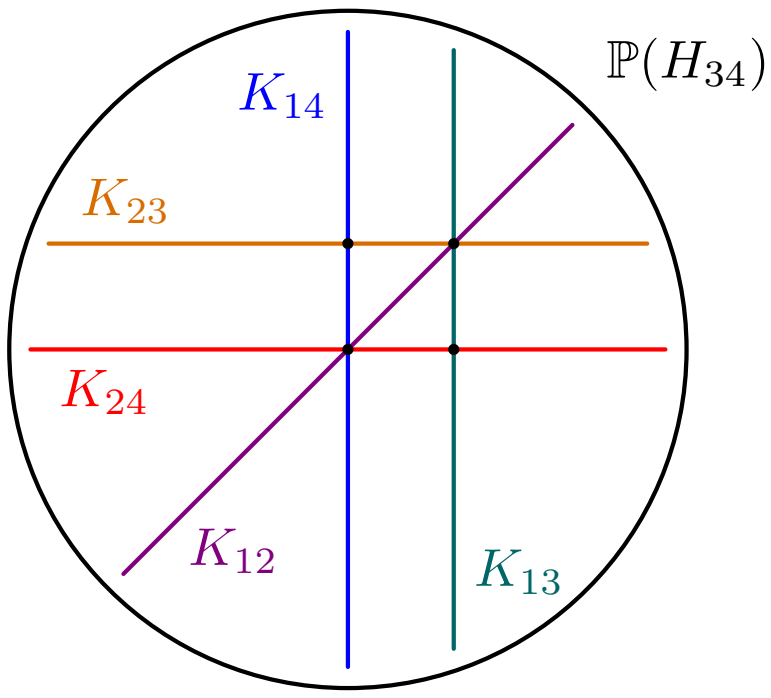
\begin{figure}[ht]
\centering
\begin{tikzpicture}[scale=.7, line cap=round,
  every node/.style={font=\small}]

  \draw[thick] (0,0) circle (3.2);
  \node[above right] at (2.25,2.25) {$\P(H_{34})$};


  \draw[thick,violet]
    ({-3/sqrt(2)},{-3/sqrt(2)}) --
    ({3/sqrt(2)},{3/sqrt(2)});
  \node[violet,below right] at (-1.7,-1.5) {$K_{12}$};

  \draw[thick,teal!80!black]
    (1,{-sqrt(8)}) -- (1,{sqrt(8)});
  \node[teal!80!black,right] at (1,-2.1) {$K_{13}$};

  \draw[thick,blue] (0,-3) -- (0,3);
  \node[blue,left] at (0,2.4) {$K_{14}$};

  \draw[thick,orange!85!black]
    ({-sqrt(8)},1) -- ({sqrt(8)},1);
  \node[orange!85!black,above] at (-2.1,1) {$K_{23}$};

  \draw[thick,red] (-3,0) -- (3,0);
  \node[red,below] at (-2.3,0) {$K_{24}$};

  \foreach \p in {(0,0),(0,1),(1,0),(1,1)}
    \fill \p circle (1.5pt);

\end{tikzpicture}
\end{figure}
\end{example}

\begin{example}
Consider the Coxeter arrangement $\cB_n$ of type $B_n$.  We have $n$ short root hyperplanes $H_i$ given by the equations $x_i=0$, 
and $2\binom n 2$ long root hyperplanes $H_{ij}^\pm$ given by the equations $x_i\pm x_j=0$.
Let $S_n^\pm$ be the hyperoctahedral group (the Coxeter group of type $B_n$).
When $n\geq 3$, $\Aut(\cB_n)$ is a quotient of $S_n^\pm \times \Gm$ by the element $(-1,-1)$ of order 2.
If $e$ is a short root, then $\Aut_e(\cB_n)\cong S_{n-1}^\pm$, and if $e$ is a long root, then $\Aut_e(\cB_n)\cong S_{n-2}^\pm\times S_2$.
Berget proved that the restriction of $W(\cB_n)$ to $S_{n-1}^\pm$ is isomorphic to the regular representation \cite[Corollary 7.2]{Berget-complex-reflection},
and one can also show that the restriction of $W(\cB_n)$ to $S_{n-2}^\pm\times S_2$ is isomorphic to a direct sum of $n-1$ copies of the regular representation.

We illustrate this below with $n=3$.  We draw $\cB_n$ projectively
in two ways, first with a short root hyperplane at infinity, and then with a long root hyperplane at infinity:

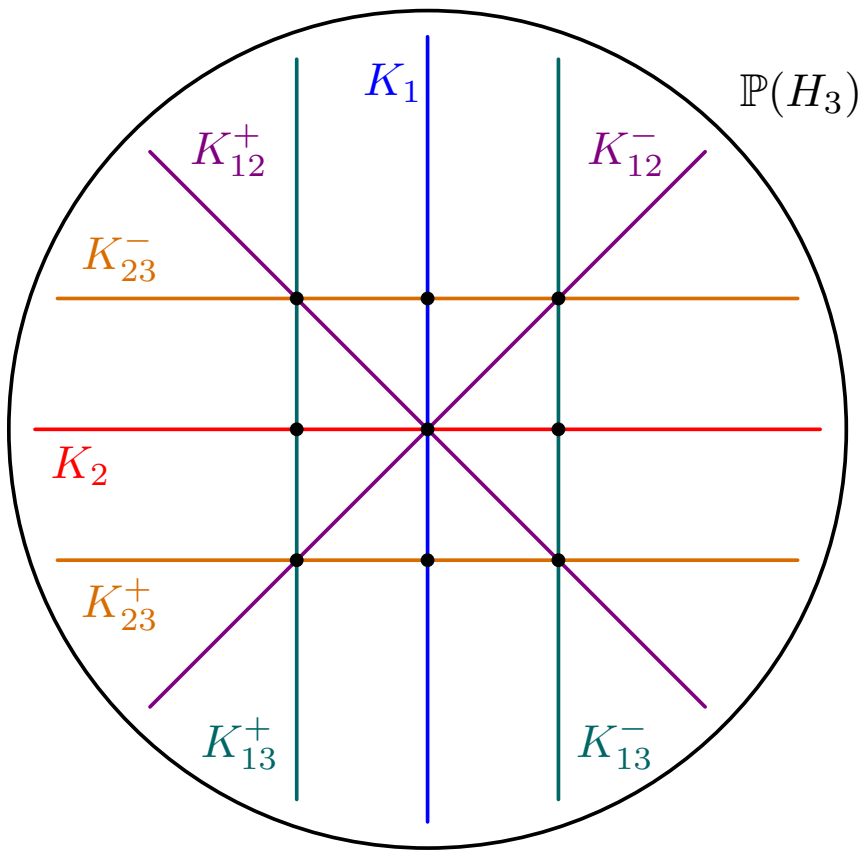
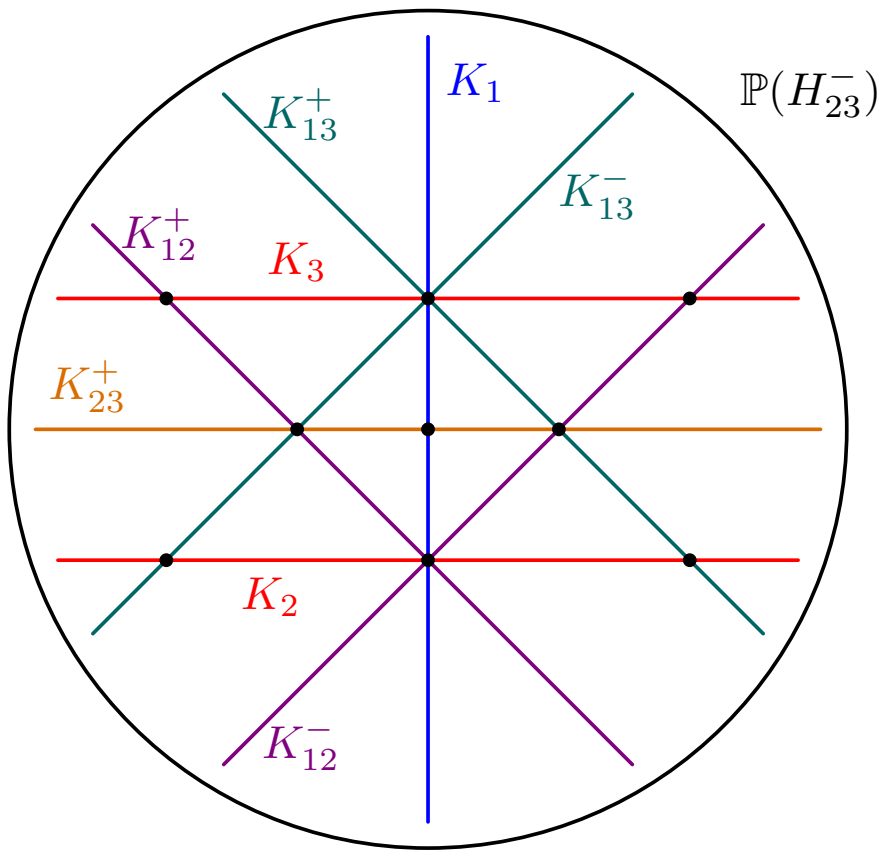
\begin{figure}[ht]
\centering
\resizebox{0.75\textwidth}{!}{%
\begin{tikzpicture}[
  line cap=round,
  every node/.style={font=\small}
]

\begin{scope}
  \draw[thick] (0,0) circle (3.2);
  \node[above right] at (2.25,2.25) {$\P(H_3)$};

  \draw[thick,blue] (0,-3) -- (0,3);
  \node[blue,left] at (.1,2.65) {$K_1$};

  \draw[thick,red] (-3,0) -- (3,0);
  \node[red,below] at (-2.65,0) {$K_2$};

  \draw[thick,teal!80!black]
    (1,{-sqrt(8)}) -- (1,{sqrt(8)});
  \node[teal!80!black,right] at (1,-2.4) {$K_{13}^{-}$};

  \draw[thick,teal!80!black]
    (-1,{-sqrt(8)}) -- (-1,{sqrt(8)});
  \node[teal!80!black,left] at (-1,-2.4) {$K_{13}^{+}$};

  \draw[thick,orange!85!black]
    ({-sqrt(8)},1) -- ({sqrt(8)},1);
  \node[orange!85!black,above] at (-2.35,1) {$K_{23}^{-}$};

  \draw[thick,orange!85!black]
    ({-sqrt(8)},-1) -- ({sqrt(8)},-1);
  \node[orange!85!black,below] at (-2.35,-1) {$K_{23}^{+}$};

  \draw[thick,violet]
    ({-3/sqrt(2)},{-3/sqrt(2)}) --
    ({3/sqrt(2)},{3/sqrt(2)});
  \node[violet,above left] at (1.95,1.8) {$K_{12}^{-}$};

  \draw[thick,violet]
    ({-3/sqrt(2)},{3/sqrt(2)}) --
    ({3/sqrt(2)},{-3/sqrt(2)});
  \node[violet,above right] at (-1.95,1.8) {$K_{12}^{+}$};

  \foreach \u in {-1,0,1}
    \foreach \v in {-1,0,1}
      \fill (\u,\v) circle (1.5pt);

\end{scope}

\begin{scope}[xshift=7.5cm]
  \draw[thick] (0,0) circle (3.2);
  \node[above right] at (2.25,2.25) {$\P(H_{23}^{-})$};

  \draw[thick,blue] (0,-3) -- (0,3);
  \node[blue,right] at (0,2.65) {$K_1$};

  \draw[thick,red]
    ({-sqrt(8)},-1) -- ({sqrt(8)},-1);
  \node[red,below] at (-1.2,-1) {$K_2$};

  \draw[thick,red]
    ({-sqrt(8)},1) -- ({sqrt(8)},1);
  \node[red,above] at (-1.0,1) {$K_3$};

  \draw[thick,orange!85!black] (-3,0) -- (3,0);
  \node[orange!85!black,above] at (-2.6,0) {$K_{23}^{+}$};

\pgfmathsetmacro{\a}{sqrt(4.25)}

\draw[thick,violet]
  ({0.5-\a},{-0.5-\a}) --
  ({0.5+\a},{-0.5+\a})
  node[pos=0.12,below] {$\;\;K_{12}^{-}$};

\draw[thick,violet]
  ({-0.5-\a},{-0.5+\a}) --
  ({-0.5+\a},{-0.5-\a})
  node[pos=0.1,above] {$\;\;K_{12}^{+}$};

\draw[thick,teal!80!black]
  ({-0.5-\a},{0.5-\a}) --
  ({-0.5+\a},{0.5+\a})
  node[pos=0.9,below] {$\;\;\;K_{13}^{-}$};

\draw[thick,teal!80!black]
  ({0.5-\a},{0.5+\a}) --
  ({0.5+\a},{0.5-\a})
  node[pos=0.12,above] {$\;\;K_{13}^{+}$};
  
  \foreach \p in {
    (0,-1),(0,0),(0,1),
    (-2,-1),(2,-1),(-2,1),(2,1),
    (-1,0),(1,0)}
    \fill \p circle (1.5pt);

\end{scope}

\end{tikzpicture}%
}
\end{figure}

In the picture on the left, the automorphism group $S_2^\pm$ is generated by reflections over the vertical, horizontal, and diagonal lines,
and it permutes the eight chambers simply transitively.  
In the picture on the right, the automorphism group $S_1^\pm\times S_2$ is generated only by vertical and horizontal reflections, and it acts simply
but not transitively on the set of chambers.
\end{example}

\begin{example}
Consider the five hyperplanes in $\R^3$ normal to the columns of the following matrix:
$$\begin{pmatrix}1 & 0 & 0& 1& 2\\0&1&0&0&-1\\0&0&1&-1&-1 \end{pmatrix}$$
As a linear space, $\cA = ([5], \R^5, L)$, where $L\subset \R^5$ is the row-span of the matrix.
We draw the hyperplane arrangement projectively in three different ways, first with $\P(H_1)$ at infinity, then with $\P(H_2)$ at infinity, and finally with $\P(H_3)$ at infinity:

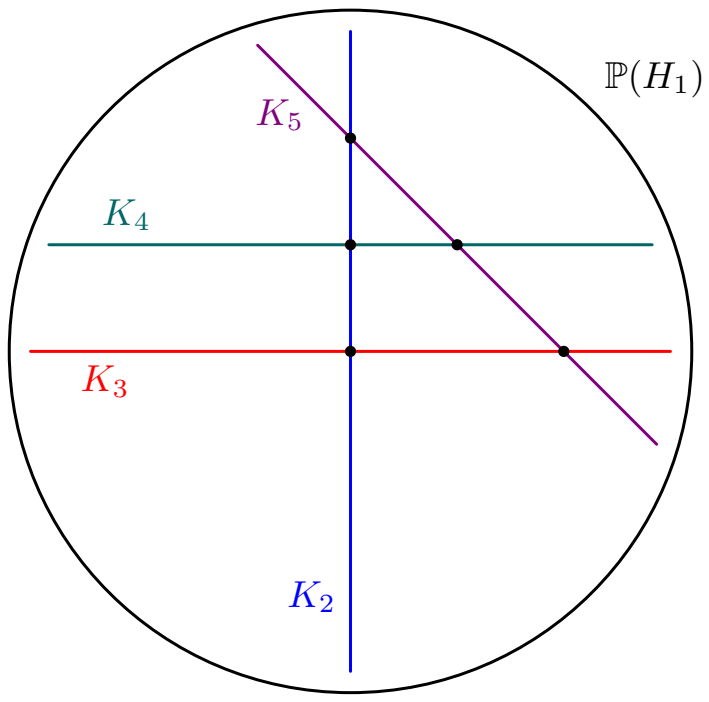
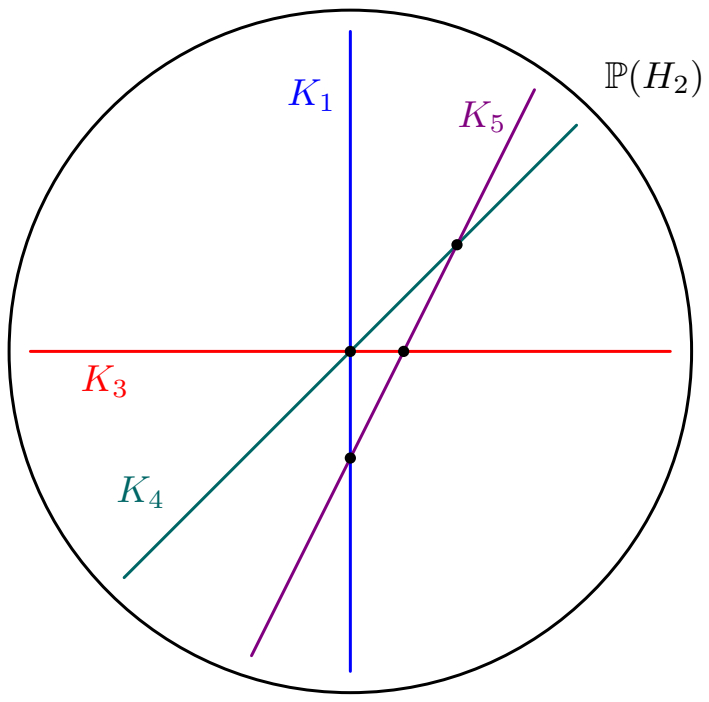
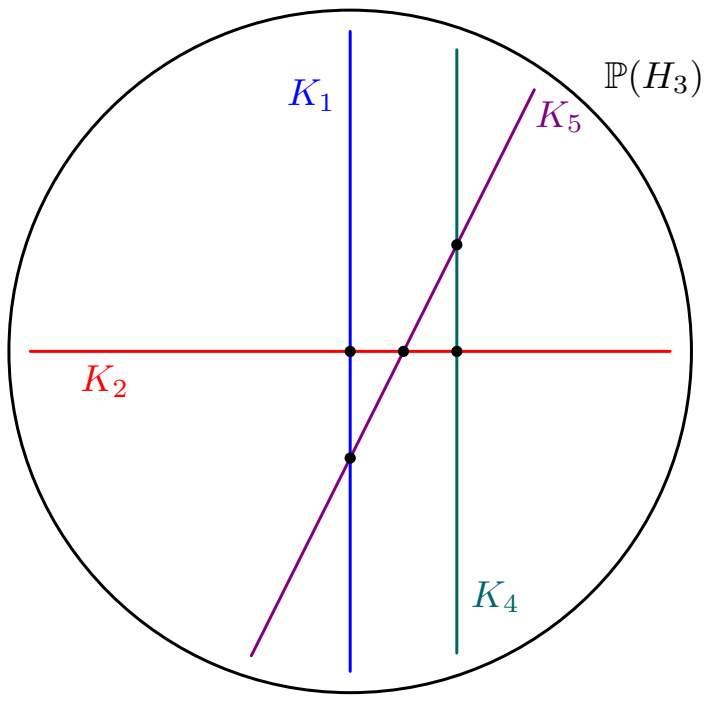
\begin{figure}[ht]
\centering
\resizebox{0.9\textwidth}{!}{%
\begin{tikzpicture}[
  line cap=round,
  every node/.style={font=\small}
]

\begin{scope}
  \draw[thick] (0,0) circle (3.2);
  \node[above right] at (2.25,2.25) {$\P(H_1)$};

  \draw[thick,blue] (0,-3) -- (0,3);
  \node[blue,left] at (0,-2.3) {$K_2$};

  \draw[thick,red] (-3,0) -- (3,0);
  \node[red,below] at (-2.3,0) {$K_3$};

  \draw[thick,teal!80!black]
    ({-sqrt(8)},1) -- ({sqrt(8)},1);
  \node[teal!80!black,above] at (-2.1,1) {$K_4$};

  \draw[thick,violet]
    ({1-sqrt(3.5)},{1+sqrt(3.5)}) --
    ({1+sqrt(3.5)},{1-sqrt(3.5)});
  \node[violet,below left] at (-0.3,2.5) {$K_5$};

  \foreach \p in {(0,0),(0,1),(0,2),(1,1),(2,0)}
    \fill \p circle (1.5pt);

\end{scope}

\begin{scope}[xshift=7.2cm]
  \draw[thick] (0,0) circle (3.2);
  \node[above right] at (2.25,2.25) {$\P(H_2)$};

  \draw[thick,blue] (0,-3) -- (0,3);
  \node[blue,left] at (0,2.4) {$K_1$};

  \draw[thick,red] (-3,0) -- (3,0);
  \node[red,below] at (-2.3,0) {$K_3$};

  \draw[thick,teal!80!black]
    ({-3/sqrt(2)},{-3/sqrt(2)}) --
    ({3/sqrt(2)},{3/sqrt(2)});
  \node[teal!80!black,above left] at (-1.6,-1.6) {$K_4$};

  \draw[thick,violet]
    ({0.4-sqrt(1.76)},{-0.2-2*sqrt(1.76)}) --
    ({0.4+sqrt(1.76)},{-0.2+2*sqrt(1.76)});
  \node[violet,left] at (1.6,2.2) {$K_5$};

  \foreach \p in {(0,0),(0,-1),(0.5,0),(1,1)}
    \fill \p circle (1.5pt);

\end{scope}

\begin{scope}[xshift=14.4cm]
  \draw[thick] (0,0) circle (3.2);
  \node[above right] at (2.25,2.25) {$\P(H_3)$};

  \draw[thick,blue] (0,-3) -- (0,3);
  \node[blue,left] at (0,2.4) {$K_1$};

  \draw[thick,red] (-3,0) -- (3,0);
  \node[red,below] at (-2.3,0) {$K_2$};

  \draw[thick,teal!80!black]
    (1,{-sqrt(8)}) -- (1,{sqrt(8)});
  \node[teal!80!black,right] at (1,-2.3) {$K_4$};

  \draw[thick,violet]
    ({0.4-sqrt(1.76)},{-0.2-2*sqrt(1.76)}) --
    ({0.4+sqrt(1.76)},{-0.2+2*sqrt(1.76)});
  \node[violet,right] at (1.6,2.2) {$K_5$};

  \foreach \p in {(0,0),(0,-1),(1,0),(1,1),(0.5,0)}
    \fill \p circle (1.5pt);

\end{scope}

\end{tikzpicture}%
}
\end{figure}
\noindent
\begin{itemize}
\item We have $\Aut_1(\cA) \cong S_2$, where the nontrivial element is the affine automorphism of the first picture that 
swaps the lines $K_2$ and $K_5$.
This automorphism takes each of the bounded chambers to itself, hence
$\Aut_1(\cA)$ acts trivially on $W(\cA)$.
\item We have $\Aut_2(\cA) \cong S_2$, where the nontrivial element is the affine automorphism of the second picture that
fixes the two intersection points on the line $K_3$ and swaps the other two intersection points.  This automorphism exchanges the two bounded chambers,
hence the restriction of $W(\cA)$ to $\Aut_2(\cA)$ is the regular representation.
\item We have $\Aut_3(\cA)\cong S_2\times S_2$.  The generator of the first factor is given by a $180^\circ$ rotation around the intersection point $K_2\cap K_5$,
and acts as the regular representation on $W(\cA)$.
The generator of the second factor swaps the lines $K_2$ and $K_5$,
and the restriction of $W(\cA)$ to this factor is trivial.
\end{itemize}
\end{example}

\vspace{\baselineskip}
\noindent
{\bf Structure of the paper:}
We first prove Theorem \ref{subring} (Section \ref{sec:subring}), then Theorem \ref{CB} (Section \ref{sec:CB}), and last Theorem \ref{image} (Section \ref{sec:image}).

\vspace{\baselineskip}
\noindent
{\bf AI declaration:}
The pictures in Section \ref{sec:canonical} were generated with the help of ChatGPT.  We also used ChatGPT to help find the appropriate reference
in the proof of Proposition \ref{dimension} and the isomorphism in Remark \ref{relation to CPII}, as well as to check for typos and mathematical errors.

\vspace{\baselineskip}
\noindent
{\bf Acknowledgments:}
We are grateful to Andy Berget, Nick Early, Matt Larson, Alexander Polishchuk, Arkady Vaintrob, Botong Wang, and Ben Young for valuable conversations. 
Both authors thank the National Science Foundation for its support.

\section{Theorem \ref{subring}}\label{sec:subring}
Let $\cA$ be a loopless linear space.
We begin our proof of Theorem \ref{subring} by proving that the restriction of $\xi_\cA$ to $\Sym L^\perp$ descends
to $\IZ(\cA^!)$.  Afterward, we use a deletion/contraction argument to show that the resulting homomorphism
$\xi_\cA:\IZ(\cA^!)\to\Delta(\cA)$ is injective.

\begin{lemma}\label{descends}
For all $0\neq \a\in L^\perp$, $\xi_\cA(\a^{m(\a)-1}) = 0$.
\end{lemma}

\begin{proof}
Let $0\neq \a\in L^\perp$ be given.  Recall that we have chosen a generator $w_e$ for $V_e^*$, and that
$L^\perp \subset V^*$, thus we may write $$\a = \sum_{e\in E} a_e w_e.$$
Let $S := \{e\in E\mid a_e\neq 0\}$ be the {\bf support} of $\a$, so that $m(\a)=|S|$.  Choose an ordering $S = \{e_1,\ldots,e_{m(\a)}\}$.
For each $i\in \{1,\ldots,m(\a)\}$, let $$\eta_i := d\chi_{e_1}
\cdots \widehat{d\chi_{e_i}} \cdots d\chi_{e_{m(\a)}}\in \Lambda^{m(\a)-1}(\cA).$$
Since $\a\in L^\perp$, we have \begin{equation}\label{it's zero}\sum_{i=1}^{m(\a)} a_{e_i} \chi_{e_i} = 0,\end{equation}
and therefore $$\eta_i = (-1)^{i-1} \frac{a_{e_i}}{a_{e_1}} \eta_1.$$
Since $\xi_\cA(w_e^2)=0$ for all $e\in E$, we have 
\begin{eqnarray*}\xi_\cA\big(\a^{m(\a)-1}\big) &=& 
(m(\a)-1)!\, \sum_{i=1}^{m(\a)} 
\prod_{j\neq i} \frac{a_{e_j}}{\chi_{e_j}} 
\otimes \eta_i \otimes\eta_i\\
&=&
(m(\a)-1)!\; \frac{a_{e_2}\cdots a_{e_{m(\a)}}}{a_{e_1}} \sum_{i=1}^{m(\a)}a_{e_i} 
\prod_{j\neq i} \chi_{e_j}^{-1} 
\otimes \eta_1 \otimes\eta_1\\
&=&
(m(\a)-1)! \;\frac{a_{e_2}\cdots a_{e_{m(\a)}}}{a_{e_1}} 
\chi_{e_1}^{-1}\cdots \chi_{e_{m(\a)}}^{-1}\sum_{i=1}^{m(\a)}a_i \chi_{e_i}
\otimes \eta_1 \otimes\eta_1,
\end{eqnarray*}
which vanishes by Equation \eqref{it's zero}.
\end{proof}

Lemma \ref{descends} implies that $\xi_\cA$ descends to
an $\F$-algebra homomorphism $$\xi_\cA:\IZ(\cA^!)\to\Delta(\cA).$$
To prove that this homomorphism is injective,
we first introduce the notions of deletion and contraction for linear spaces.  Fix an element $e\in E$.
Let $$E' = E'' = E\setminus\{e\} \and V' = V'' = \bigoplus_{f\neq e} V_f.$$
We define the {\bf deletion} $\cA' := (E',V',L')$ and the {\bf contraction} $\cA'' := (E'',V'',L'')$,
where $L'$ is the projection of $L$ to $V'$ and $L'' = L \cap V''$.
In the language of hyperplane arrangements, the deletion corresponds to deleting a hyperplane and the contraction
corresponds to restricting to a hyperplane.  Note that $(\cA')^! \cong (\cA^!)''$.

We say that $e$ and $f$ are {\bf parallel} in $\cA$ if $\chi_e$ is proportional to $\chi_f$.
Since $\cA$ is loopless, the deletion $\cA'$ is also loopless, and
$f$ is a loop in the contraction $\cA''$ if and only if $e$ and $f$ are parallel in $\cA$.
The projection from $L$ to $L'$ induces an inclusion 
$$\theta_e:\OT(\cA')\otimes \Lambda(\cA')\otimes\Lambda(\cA')\to 
\OT(\cA)\otimes \Lambda(\cA)\otimes\Lambda(\cA),$$ which is an isomorphism if $e$ and $f$ are parallel.
It also induces an inclusion from $(L')^\perp$ to $L^\perp$, and thereby a homomorphism
$$\zeta_e:\IZ((\cA')^!)\to\IZ(\cA^!).$$
These maps are related by the following
commutative diagram:
\begin{equation}\label{deletion diagram}
\begin{tikzcd}
\IZ((\cA')^!) \ar[r,"\zeta_e"]\ar[dd,"\xi_{\cA'}"] & \IZ(\cA^!) \ar[dd,"\xi_{\cA}"] \\ \\ 
\Delta(\cA') \ar[r,"\theta_e"] & \Delta(\cA).
\end{tikzcd}
\end{equation}
If $e$ is a coloop in $\cA$, then $\zeta_e$ and $\theta_e$ are isomorphisms in Diagram \eqref{deletion diagram}.
If $e$ and $f$ are parallel in $\cA$, then there exists an element $\a = a_ew_e + a_fw_f\in L^\perp$, and 
the fact that $\a^1=0\in \IZ(\cA^!)$ again implies that $\zeta_e$ and $\theta_e$ are isomorphisms. 

We now turn our attention to contractions.
Suppose that there is no element $f\in E\setminus\{e\}$ parallel to $e$, so that $\cA''$ is loopless.
Consider the linear map $$\delta_e:\Sym V^*\to \Sym (V')^*$$
given by taking a partial derivative with respect to $w_e$ and then setting $w_e$ equal to zero.

\begin{lemma}\label{IZ exact}
The restriction of $\delta_e$ to $\Sym L^\perp$ has image in $\Sym (L'')^\perp$, and descends to a vector space
homomorphism $\delta_e:\IZ(\cA^!)\to \IZ((\cA'')^!)$.
If $e$ is not a coloop in $\cA$, the sequence
$$0\to \IZ((\cA')^!)\overset{\zeta_e}{\longrightarrow} \IZ(\cA^!)\overset{\delta_e}{\longrightarrow}\IZ((\cA'')^!)\to 0$$
is exact.  In particular, $\zeta_e$ is injective.
\end{lemma}

\begin{proof}
This lemma is stated in \cite[Proposition 4.4(1)]{ArPo}.  There is a flaw in the argument, which in fact only proves that the sequence
is right-exact.  However, the lemma follows from right-exactness and the dimension calculation in \cite[Theorem 5.9]{Zonotopal},
as pointed out in \cite{ArPo-correction}.
\end{proof}

Let $$\tilde\Delta(\cA) := \xi_\cA(\Sym V^*)\subset\OT(\cA)\otimes \Lambda(\cA) \otimes \Lambda(\cA).$$
The crucial property of this subring is that every element of $\tilde\Delta(\cA)$ can be expressed
using elements of $\OT(\cA)$ with at worst simple poles along the hyperplanes.
Choose an element $\beta_e\in L$ with $\langle \beta_e,\chi_e\rangle = 1$, and define
$$\kappa_e:\tilde\Delta(\cA) \to \tilde\Delta(\cA'')$$ by the formula
$$\kappa_e(f\otimes\eta_1\otimes \eta_2) := \big(\chi_ef\otimes\iota_{\beta_e}(\eta_1)\otimes\iota_{\beta_e}(\eta_2)\Big)\Big{|}_{H_e}.$$
By evaluating on monomials in the $w$-variables, we see that we have the following commutative square:
\[
\begin{tikzcd}
\Sym V^* \ar[r, "\delta_e"]\ar[dd,"\xi_{\cA}"] &\Sym (V'')^*\ar[dd,"\xi_{\cA''}"] \\ \\ 
\tilde\Delta(\cA) \ar[r,"\kappa_e"] & \tilde\Delta(\cA'').
\end{tikzcd}
\]
If we  restrict from $\Sym V^*$ and $\Sym (V'')^*$ to $\Sym L^\perp$ and $\Sym (L'')^\perp$, and then descend to $\IZ(\cA^!)$ and $\IZ((\cA'')^!)$
using Lemma \ref{descends}, we obtain the following commutative diagram:
\begin{equation}\label{contraction diagram}
\begin{tikzcd}
\IZ(\cA^!) \ar[r, "\delta_e"]\ar[dd,"\xi_{\cA}"] & \IZ((\cA'')^!) \ar[dd,"\xi_{\cA''}"]\\ \\ 
\Delta(\cA) \ar[r,"\kappa_e"] & \Delta(\cA'').
\end{tikzcd}
\end{equation}

\excise{
\begin{lemma}\label{commutes}
Suppose that there is no element $f\in E\setminus\{e\}$ parallel to $e$.
The following diagram commutes:
\begin{equation}\label{contraction diagram}
\begin{tikzcd}
\IZ(\cA^!) \ar[r, "\delta_e"]\ar[dd,"\xi_{\cA}"] & \IZ((\cA'')^!) \ar[dd,"\xi_{\cA''}"]\\ \\ 
\Delta(\cA) \ar[r,"\kappa_e"] & \Delta(\cA'')
\end{tikzcd}
\end{equation}
\end{lemma}

\begin{proof}
It will be sufficient to prove
that the following square commutes:
\[
\begin{tikzcd}
\Sym V^* \ar[r, "\delta_e"]\ar[dd,"\xi_{\cA}"] &\Sym (V'')^*\ar[dd,"\xi_{\cA''}"] \\ \\ 
\OT(\cA)\otimes \Lambda(\cA) \otimes \Lambda(\cA) \ar[r,"\kappa_e"] & \OT(\cA'')\otimes \Lambda(\cA'') \otimes \Lambda(\cA'')
\end{tikzcd}
\]
Consider a monomial $\prod_{f\in E} w_f^{n_f}\in \Sym V^*$.  If there is any element $e$ for which $n_e>1$, this
monomial is killed by either path along the square.  The same is true if $n_e=0$.  Thus we may restrict our attention to monomials
of the form $\prod_{f\in S} w_f$, where $e\in S\subset E$.  The fact that $\Res_{H_e}\left(\chi_e^{-1}d\chi_e\right)=1$
implies that this monomial maps to the same element of $\OT(\cA'')\otimes \Lambda(\cA'') \otimes \Lambda(\cA'')$
via either path along the square.
\end{proof}
}

\begin{proof}[Proof of Theorem \ref{subring}]
Let $\cA$ be a loopless linear space.  The statement that the restriction of $\xi_\cA$ to $\Sym L^\perp$
descends to $\IZ(\cA^!)$ follows from Lemma \ref{descends}, and its image is equal to $\Delta(\cA)$ by definition.
So we need only prove that the resulting
homomorphism is injective.  We will proceed by induction on the cardinality of $E$.  The case where $E$
is empty is trivial.

Choose an element $e\in E$ to be contracted and deleted.
If $e$ is a coloop or if $e$ is parallel to another element $f\in E$, then $\zeta_e$ and $\theta_e$ are isomorphisms.
The map $\xi_{\cA'}$ is injective by our inductive hypothesis, and the map $\xi_\cA$ is therefore also injective
by Diagram \eqref{deletion diagram}.
Now suppose that $e$ is not a coloop and is not parallel to any other element.  
Diagrams \eqref{deletion diagram} and \eqref{contraction diagram} combine to form the following commutative diagram,
where the top row is short exact by Lemma \ref{IZ exact}:
\[
\begin{tikzcd}
\IZ((\cA')^!) \ar[r,"\zeta_e"]\ar[dd,"\xi_{\cA'}"] & \IZ(\cA^!) \ar[r, "\delta_e"]\ar[dd,"\xi_{\cA}"] & \IZ((\cA'')^!) \ar[dd,"\xi_{\cA''}"]\\ \\ 
\Delta(\cA') \ar[r,"\theta_e"] & \Delta(\cA) \ar[r,"\kappa_e"] & \Delta(\cA'').
\end{tikzcd}
\]
Our inductive hypothesis implies that $\xi_{\cA'}$ and $\xi_{\cA''}$ are both injective.
Suppose that $\sigma\in\IZ(\cA^!)$ and $\xi_\cA(\sigma)=0$.
Then $$0=\kappa_e(0) = (\kappa_e\circ\xi_\cA)(\sigma) = (\xi_{\cA''}\circ\delta_e)(\sigma).$$
Since $\xi_{\cA''}$ is injective, this implies that $\delta_e(\sigma)=0$.  By exactness of the top row,
there exists $\sigma'\in\IZ((\cA')^!)$ such that $\sigma = \zeta_e(\sigma')$.  Then
$$0 = \xi_\cA(\sigma) = (\xi_\cA\circ\zeta_e)(\sigma') = (\theta_e\circ\xi_{\cA'})(\sigma').$$
But $\theta_e$ and $\xi_{\cA'}$ are both injective, so $\sigma'=0$, and therefore $\sigma=0$.
\end{proof}

\begin{remark}
The isomorphism $\xi_\cA:\IZ(\cA^!)\to\Delta(\cA)$
factors through the algebra
$$\Sym V^*\Big{/}\langle \a^{m(\a)-1}\mid 0\neq \a\in L^\perp\rangle 
+ \langle w_e^2\mid e\in E\rangle.$$
If $\cA$ is {\bf unimodular} (see, for example, \cite[Remark 1.3]{CPII}), then this algebra
is isomorphic to the {\bf Artinian Orlik--Terao} algebra $\AOT(\cA)$ \cite{OT-OT,ST-OT}.
Thus, in the unimodular case, Theorem \ref{subring} implies that $\IZ(\cA^!)$ injects into $\AOT(\cA)$.
This injectivity of this map was originally proved, using very different methods, 
in an unpublished manuscript of Kirillov and Nenashev \cite[Theorem 7]{KN}.
\end{remark}

\section{Theorem \ref{CB}}\label{sec:CB}
For any $\mu,\nu\in L^*\setminus\{0\}$ and $\sigma\in W(\cA)$, let 
$$\hat\varphi_{\mu,\nu}(\sigma) := \xi_\cA(\sigma)\cdot 1\otimes d\mu\otimes d\nu \in\OT^{r-1}(\cA)\otimes\det(\cA)\otimes\det(\cA),$$ so that $\varphi_{\mu,\nu}(\sigma) = \mu^{-1}\nu^{-1}\hat\varphi_{\mu,\nu}(\sigma)$.
Let $\beta\in L$ be an element with the property that $\langle \beta, \chi_e\rangle \neq 0$ for all $e\in E$,
so that it makes sense to consider the evaluation
$$\hat\varphi_{\mu,\nu}(\sigma)(\beta)\in \det(\cA)\otimes\det(\cA).$$
The following key lemma says that $\hat\varphi_{\mu,\nu}(\sigma)$ vanishes on the perp spaces to $\mu$ and $\nu$ and therefore that,
contrary to appearance, $\varphi_{\mu,\nu}(\sigma)$ does not have poles along these hyperplanes unless they are part of the hyperplane arrangement.

\begin{lemma}\label{the hard part}
If $\langle\beta,\mu\rangle = 0$ or $\langle\beta,\nu\rangle = 0$, then $\hat\varphi_{\mu,\nu}(\sigma)(\beta)=0$.
\end{lemma}

\begin{proof}
By symmetry, it is sufficient to consider the case where $\langle\beta,\mu\rangle = 0$.
Since $\Sym^{r-1}L^\perp$ is generated by elements of the form $\frac{\a^{r-1}}{(r-1)!}$ for $\a\in L^\perp$, 
and $W(\cA)$ is a quotient of $\Sym^{r-1}L^\perp$, we may assume that $\sigma$ is represented by an element of this form.
We write
$$\a = \sum_{e\in E} a_e w_e,$$
and the fact that $\a\in L^\perp$ means that $$\sum_{e\in E} a_e \chi_e=0.$$
For any $S\subset E$ of cardinality $r-1$, let $$a_S := \prod_{e\in S}a_e\in\F\and w_S := \prod_{e\in S} w_e\in \Sym^{r-1}V^*.$$
Then $$\frac{\a^{r-1}}{(r-1)!} = \sum_{S\in\binom{E}{r-1}} a_S w_S + \tau,$$
where $\tau\in \langle w_e^2\mid e\in E\rangle\subset \Sym V^*$.

For convenience, we choose an identification $E\cong\{1,\ldots,n\}$ and
an ordered basis $(x_1,\ldots,x_r)$ for $L$.  Let $\omega\in\det(\cA)$ be the unique element with the property that
$\omega(x_1,\ldots,x_r)=1$.
For any $S = \{e_1,\ldots,e_{r-1}\}\subset E$ with $e_1<\cdots<e_{r-1}$, we define $x_S\in L$
by the formula
$$d\chi_{e_1}\cdots d\chi_{e_{r-1}} d\chi = \langle x_S, \chi\rangle\omega$$
for all $\chi\in L^*$.
Since $\xi_\cA(w_e^2) = 0$ for all $e\in E$, we have 
$$\hat\varphi_{\mu,\nu}(\sigma)(\beta) 
= \sum_S \prod_{e\in S}\frac{a_e}{\langle\beta,\chi_e\rangle} x_S(\mu)x_S(\nu)\otimes\omega\otimes\omega\in\det(\cA)\otimes\det(\cA).$$
For all $1\leq i\leq r$ and $1\leq e\leq n$, let $\chi_{ie} := \langle x_i,\chi_e\rangle \in\F$.
Let $\mu_i = \langle x_i, \mu\rangle$, $\nu_i = \langle x_i, \nu\rangle$, and $$\beta = \sum_{i=1}^r \beta_i x_i.$$

Let $M$ be the $r\times n$ matrix with entries $M_{ie} = \chi_{ie}$.
For any $i\in\{1,\ldots,r\}$, let $M(i)$ be the $(r-1)\times n$ submatrix of $M$ obtained by deleting the $i^{\operatorname{th}}$ row.
For any $S = \{e_1,\ldots,e_{r-1}\}\subset E$, let $M(i,S)$ be the $(r-1)\times (r-1)$ matrix obtained from $M(i)$
by keeping only the $r-1$ columns corresponding to elements of $S$.
Then $$x_S(\mu) = \sum_{i=1}^r (-1)^{r-i} \mu_i \det M(i,S),$$ and therefore
$$\hat\varphi_{\mu,\nu}(\sigma)(\beta) = \left(\sum_{i=1}^r\sum_{j=1}^r (-1)^{i+j} \mu_i \nu_j \sum_S \prod_{e\in S}\frac{a_e}{\langle\beta,\chi_e\rangle} \det M(i,S)\det M(j,S)\right)\otimes\omega\otimes\omega.$$

Consider the $r\times r$ matrix $N$ with entries
$$N_{ij} := \sum_{e\in E} \frac{a_e}{\langle\beta,\chi_e\rangle} \chi_{ie} \chi_{je}.$$
For any $i,j\in\{1,\ldots,r\}$, let $N(i,j)$ be the matrix obtained from $N$ by deleting the $i^{\operatorname{th}}$ row and the $j^{\operatorname{th}}$ column.
Then the Cauchy--Binet theorem allows us to write
$$\hat\varphi_{\mu,\nu}(\sigma)(\beta) =\left( \sum_{i=1}^r\sum_{j=1}^r (-1)^{i+j} \mu_i\nu_j \det N(i,j)\right)\otimes\omega\otimes\omega = \Big(\mu^T\cdot \adj(N)\cdot \nu\Big)\otimes\omega\otimes\omega,$$
where $\adj(N)$ is the adjugate matrix of $N$.

We observe that $\beta\cdot N=0$, because for all $i\in \{1,\ldots,r\}$, we have
$$\sum_{j=1}^r \b_j N_{ij} = \sum_{j=1}^r\b_j \sum_{e\in E} \frac{a_e}{\langle\beta,\chi_e\rangle} \chi_{ie} \chi_{je}
= \sum_{e\in E} \langle\beta,\chi_e\rangle\frac{a_e}{\langle\beta,\chi_e\rangle} \chi_{ie} 
= \sum_{e\in E} a_e \chi_{ie} = 0.$$
This implies that $\adj(N)$ has rank at most 1, with its image contained in the line spanned by $\beta$.  
Since $\langle\beta,\mu\rangle=0$, this means that $\mu^T\cdot \adj(N)=0$,
and therefore that $\hat\varphi_{\mu,\nu}(\sigma)(\beta)=0$.
\end{proof}

\begin{proof}[Proof of Theorem \ref{CB}]
If $r = 0$, then since $\cA$ is loopless, $E$ must be empty,
and the source and target are both zero.  
Otherwise, fix $\beta$ as in Lemma \ref{the hard part}.  The expression $\hat\varphi_{\mu,\nu}(\sigma)(\beta)\in\det(\cA)\otimes\det(\cA)$ 
is bilinear in $\mu$ and $\nu$,
thus Lemma \ref{the hard part} implies that there is an element $c(\sigma,\beta)\in\det(\cA)\otimes\det(\cA)$ such
that $$\hat\varphi_{\mu,\nu}(\sigma)(\beta) = c(\sigma,\beta)\langle\beta,\mu\rangle \langle\beta,\nu\rangle.$$
This means that $\varphi_{\mu,\nu}(\sigma)(\beta) = c(\sigma,\beta)$, which does not depend on $\mu$ or $\nu$.
Choosing $e\in E$ and taking $\mu=\nu=\chi_e$, we see that
$\varphi_{\mu,\nu}(\sigma)\in\OT^{r+1}(\cA)\otimes\det(\cA)\otimes\det(\cA)$.

Suppose that $\varphi_\cA(\sigma) = 0$.  Then, for any $\mu,\nu\in L^*\setminus\{0\}$, we have
$$0 = \varphi_\cA(\sigma) = \varphi_{\mu,\nu}(\sigma) = (\mu^{-1}\nu^{-1}\otimes d\mu\otimes d\nu)\cdot \xi_\cA(\sigma).$$
This implies that $\xi_\cA(\sigma)=0$, and therefore that $\sigma=0$ by Theorem \ref{subring}.
\end{proof}

We conclude this section with three examples illustrating Lemma \ref{the hard part} and Theorem \ref{CB}.

\begin{example}\label{three}
Suppose that $E=\{1,2,3\}$ and $L=\Q^2=\Q\{x_1,x_2\}$, with $\chi_1=\binom 1 0$, $\chi_2 = \binom 0 1$,
and $\chi_3 = \binom{1}{1}$.
Let $\omega = d\chi_1 d\chi_2\in \wedge^2 L^* = \det(\cA)$, and let $\sigma = w_1+w_2-w_3\in L^\perp = \W(\cA)$.
Then $$\xi_\cA(\sigma) = \chi_1^{-1}\otimes d\chi_1 \otimes d\chi_1 + \chi_2^{-1}\otimes d\chi_2 \otimes d\chi_2 - \chi_3^{-1}\otimes d\chi_3 \otimes d\chi_3\in \Delta(\cA).$$
Choose an arbitrary pair of nonzero vectors $\mu = \binom{\mu_1}{\mu_2}$ and $\nu = \binom{\nu_1}{\nu_2}$, both of which
we regard as elements of $L^*$.
We have $$d\chi_1 d\mu = \mu_2\omega,\qquad d\chi_2 d\mu = -\mu_1\omega,\and d\chi_3 d\mu = (\mu_2-\mu_1)\omega,$$
and similarly for $\nu$.  Thus
\begin{eqnarray*}\hat\varphi_{\mu,\nu}(\sigma) &=& \left(\frac{\mu_2\nu_2}{\chi_1} + \frac{\mu_1\nu_1}{\chi_2} - \frac{(\mu_2-\mu_1)(\nu_2-\nu_1)}{\chi_3}\right)\otimes\omega\otimes\omega\\
&=& \left(\frac{\chi_2\chi_3\mu_2\nu_2 + \chi_1\chi_3\mu_1\nu_1 - \chi_1\chi_2(\mu_2-\mu_1)(\nu_2-\nu_1)}{\chi_1\chi_2\chi_3}\right)
\otimes\omega\otimes\omega.
\end{eqnarray*}
For any $\beta = (\beta_1, \beta_2)\in L$, we have
\begin{eqnarray*}&& \langle\b,\chi_2\rangle\langle\b,\chi_3\rangle\mu_2\nu_2 + \langle\b,\chi_1\rangle\langle\b,\chi_3\rangle\mu_1\nu_1 - \langle\b,\chi_1\rangle\langle\b,\chi_2\rangle(\mu_2-\mu_1)(\nu_2-\nu_1)\\
&=& \b_2(\b_1+\b_2)\mu_2\nu_2 + \b_1(\b_1+\b_2)\mu_1\nu_1 - \b_1\b_2(\mu_2-\mu_1)(\nu_2-\nu_1)\\
&=& (\b_1\mu_1 + \b_2\mu_2)(\b_1\nu_1+\b_2\nu_2)\\
&=& \langle\beta,\mu\rangle \langle\beta,\nu\rangle,
\end{eqnarray*}
thus $$\hat\varphi_{\mu,\nu}(\sigma)  = \frac{\mu\nu}{\chi_1\chi_2\chi_3}\otimes\omega\otimes\omega \and 
\varphi_\cA(\sigma) = \varphi_{\mu,\nu}(\sigma) = \frac{1}{\chi_1\chi_2\chi_3}\otimes\omega\otimes\omega.$$

We can see directly that the conclusion of Lemma \ref{the hard part} holds, but let us
follow the path of our proof via the Cauchy--Binet theorem.  
We have the matrix
$$N = \begin{pmatrix} \frac{1}{\beta_1} + \frac{-1}{\beta_1+\beta_2} & \frac{-1}{\beta_1+\beta_2}\\
\frac{-1}{\beta_1+\beta_2} & \frac{1}{\beta_2} + \frac{-1}{\beta_1+\beta_2}\end{pmatrix},$$
so $$\operatorname{adj}(N) = \begin{pmatrix} \frac{1}{\beta_2} + \frac{-1}{\beta_1+\beta_2} & \frac{1}{\beta_1+\beta_2}\\
\frac{1}{\beta_1+\beta_2} & \frac{1}{\beta_1} + \frac{-1}{\beta_1+\beta_2}\end{pmatrix}$$
and 
\begin{eqnarray*}\mu^T\cdot \adj(N)\cdot \nu &=& \frac{\mu_1\nu_1}{\beta_2} - \frac{\mu_1\nu_1}{\beta_1+\beta_2}
+ \frac{\mu_1\nu_2}{\beta_1+\beta_2} + \frac{\mu_2\nu_1}{\beta_1+\beta_2} +  \frac{\mu_2\nu_2}{\beta_1} - \frac{\mu_2\nu_2}{\beta_1+\beta_2}\\
&=& \frac{\mu_1\nu_1}{\beta_2} + \frac{\mu_2\nu_2}{\beta_1} - \frac{(\mu_2-\mu_1)(\nu_2-\nu_1)}{\beta_1+\beta_2}\\
&=& \frac{\langle\b,\mu\rangle\langle\b,\nu\rangle}{\langle\b,\chi_1\rangle\langle\b,\chi_2\rangle\langle\b,\chi_3\rangle},
\end{eqnarray*}
so $\hat\varphi_{\mu,\nu}(\sigma)(\beta) = \left(\mu^T\cdot \adj(N)\cdot \nu\right)\otimes\omega\otimes\omega$.
We can check that $(\beta_1,\beta_2)\cdot N = 0$, and that
$$\operatorname{adj}(N) = \begin{pmatrix}\frac{1}{\beta_2(\b_1+\b_2)} \\ \frac{1}{\beta_1(\b_1+\b_2)}\end{pmatrix}\cdot (\beta_1,\beta_2).$$
Thus, if $\langle\beta,\mu\rangle=0$, we have $\hat\varphi_{\mu,\nu}(\sigma)(\beta) = \left(\mu^T\cdot \operatorname{adj}(N) \cdot \nu\right)\otimes\omega\otimes\omega = 0$.
\end{example}

\begin{example}\label{Kn}
Consider the example of $\cA_{K_n}$.  Concretely, we have $E=\{(i,j)\mid 1\leq i<j\leq n\}$,
the $\Q$-vector space $L$ has dimension $n-1$, and $L^*$ is generated by vectors $\chi_{i,j}$ satisfying the relations
\begin{equation}\label{Kn relation}\chi_{i_1,i_m} = \chi_{i_1,i_2} + \chi_{i_2,i_3} + \cdots + \chi_{i_{m-1},i_m}\end{equation} 
for any $i_1<i_2 < \cdots < i_m$.
Note that the linear space in Example \ref{three} is isomorphic to $\cA_{K_3}$.

Let $\omega := d\chi_{1,2} d\chi_{2,3} \cdots  d\chi_{(n-1),n}\in \det(\cA)$.
Let $\a := w_{1,2} + w_{2,3} + \cdots + w_{(n-1),n} - w_{1,n}\in L^\perp$ be the element of $L^\perp$
corresponding to the relation \eqref{Kn relation}, and let $\sigma := \frac{1}{(n-2)!}\a^{n-2}\in\W(\cA_{K_n})$.
Then $\xi_{\cA_{K_n}}(\sigma)$ has $\binom{n}{2}$ terms, but only one of them survives multiplication by $1\otimes d\chi_{(n-1),n} \otimes d\chi_{1,n}$,
hence
\begin{eqnarray*} \varphi_{\cA_{K_n}}(\sigma) 
&=& \varphi_{\chi_{(n-1),n},\chi_{1,n}}(\sigma)\\
&=& \xi_{\cA_{K_n}}(\sigma) \cdot \chi_{(n-1),n}^{-1}\chi_{1,n}^{-1}\otimes d\chi_{(n-1),n} \otimes d\chi_{1,n}\\
&=& \chi_{1,2}^{-1}\chi_{2,3}^{-1}\cdots \chi_{(n-1),n}^{-1}\chi_{1,n}^{-1}\otimes \omega\otimes \omega.
\end{eqnarray*}

If we apply a permutation $\pi$ of $[n]$ to $\a$, we obtain another element $x_\pi\in L^\perp$, depending (up to sign) only on the corresponding Hamiltonian cycle in $K_n$.  There are $(n-1)!/2$ Hamiltonian cycles, and the corresponding classes $x_\pi^{n-2}$ span $\W(\cA_{K_n})$.
These classes are not independent,
however, as $\beta(\cA_{K_n})=(n-2)!$.  Note that the linear relations between
the elements $\varphi(x_\pi^{n-2})$ are not obvious, but Theorem \ref{CB} implies that their span has dimension $(n-2)!$.
\end{example}

\begin{example}\label{K23}
This example provides details for the formulas stated in Example \ref{K23-brief}.  Consider the linear space $\cA = \cA_{K_{2,3}}$ associated with
the complete bipartite graph $K_{2,3}$:
  
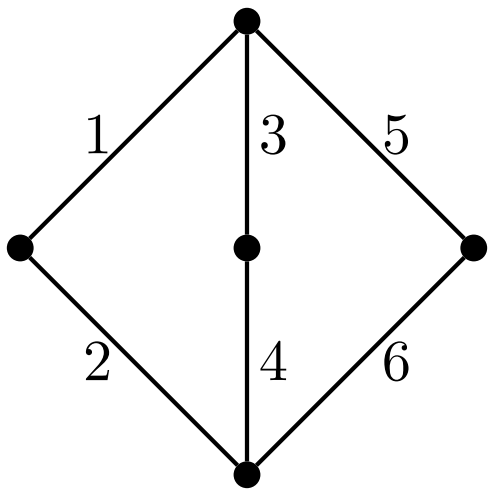
\begin{center}
    \begin{tikzpicture}[scale=.75]
      \node[circle,draw,fill=black,inner sep = .15em] (a) at (0,0) {};
      \node[circle,draw,fill=black,inner sep = .15em] (b) at (0,2) {};
      \node[circle,draw,fill=black,inner sep = .15em] (c) at (0,-2) {};
      \node[circle,draw,fill=black,inner sep = .15em] (d) at (2,0) {};
      \node[circle,draw,fill=black,inner sep = .15em] (e) at (-2,0) {};
      \draw[-, thick] (b) to node[right]{\!3} (a);
      \draw[-, thick] (b) to node[right]{5} (d);
      \draw[-, thick] (b) to node[left]{1} (e);
      \draw[-, thick] (c) to node[right]{6} (d);
      \draw[-, thick] (c) to node[left]{2} (e);
      \draw[-, thick] (c) to node[right]{\!4} (a);
      \end{tikzpicture}
  \end{center}
The vector space $L$ has dimension 4, and $L^*$ has generators
$\chi_1,\ldots,\chi_6$ satisfying the relations $\chi_1+\chi_2=\chi_3+\chi_4=\chi_5+\chi_6$.
The subspace $L^\perp\subset\Q^6$ is generated by $\a = w_1 + w_2 - w_3 - w_4$ and $\b = w_3 + w_4 - w_5 - w_6$, and we have
$$\IZ(\cA^!) = \Q[\a, \b]/\langle \a^3, \b^3, (\a + \b)^3\rangle.$$
In particular, $\W(\cA)$ is 1-dimensional, and is generated by $\sigma = \frac 1 2 \a^2\b$.  Since $K_{2,3}$ is a graph with 5 vertices,
this example may be regarded as a sub-example of Example \ref{Kn} when $n=5$.  However, since $K_{2,3}$ does not have any Hamiltonian cycles,
the calculation of $\varphi_\cA(\sigma)$ does not fit into the form of the calculation that we did in Example \ref{Kn}.

Let $\omega= d\chi_1 d\chi_2 d\chi_3 d\chi_5\in \det(\cA)$.
We have $$\varphi_\cA(\sigma) = \varphi_{\chi_3,\chi_4}(\sigma) = \xi(\sigma)\cdot \chi_3^{-1}\chi_4^{-1}\otimes d\chi_3 \otimes d\chi_4.$$
Furthermore
$$\sigma = - w_1w_2w_5 - w_1w_2w_6 + \tau,$$
where $\tau \in \langle w_1^2, w_2^2, w_3, w_4, w_5^2, w_6^2\rangle$.
Since $\xi_\cA(w_i^2) = 0$ for all $i$ and $\xi_\cA(w_i)\cdot 1\otimes d\chi_3 \otimes d\chi_4 = 0$ for $i\in\{3,4\}$,
this implies that
\begin{eqnarray*}\varphi_\cA(\sigma) &=& \xi_\cA(- w_1w_2w_5 - w_1w_2w_6) \cdot \chi_3^{-1}\chi_4^{-1}\otimes d\chi_3 \otimes d\chi_4\\
&=& \frac{-1}{\chi_1\chi_2\chi_3\chi_4\chi_5} \otimes (d\chi_1 d\chi_2 d\chi_5  d\chi_3) \otimes (d\chi_1 d\chi_2 d\chi_5  d\chi_4)\\
&& + \frac{-1}{\chi_1\chi_2\chi_3\chi_4\chi_6} \otimes (d\chi_1 d\chi_2 d\chi_6  d\chi_3) \otimes (d\chi_1 d\chi_2 d\chi_6  d\chi_4)\\
&=& \frac{-1}{\chi_1\chi_2\chi_3\chi_4\chi_5} \otimes (-\omega)\otimes \omega + \frac{-1}{\chi_1\chi_2\chi_3\chi_4\chi_6} \otimes \omega \otimes (-\omega).
\end{eqnarray*}
Thus
$$\varphi_\cA(\sigma) = \left(\frac{1}{\chi_1\chi_2\chi_3\chi_4\chi_5} 
+ \frac{1}{\chi_1\chi_2\chi_3\chi_4\chi_6}\right) \otimes\omega\otimes\omega
= \left(\frac{\pi}{\chi_1\chi_2\chi_3\chi_4\chi_5\chi_6}\right)\otimes\omega\otimes\omega,$$
where $\pi = \chi_5+\chi_6=\chi_3+\chi_4=\chi_2+\chi_1$.
\end{example}

\section{Theorem \ref{image}}\label{sec:image}
To prove Theorem \ref{image}, we will first prove that $\im(\psi_{\cA,e})\subset\ker(\partial_e)\otimes\det(\cA)$ (Proposition \ref{first inclusion}), 
and then prove that $\ker(\partial_e)\subset\Reg_e(\cA)$ (Proposition \ref{second inclusion}).
Finally, we will show that $\dim\Reg_e(\cA) = \beta(\cA)$ (Proposition \ref{dimension}).  Since we already know that $\dim\im(\psi_{\cA,e}) = \beta(\cA)$, this will imply that both inclusions are 
equalities.

Given any subset $T \subseteq E$, we write $$u_T := \prod_{f \in T}u_f\in\OS(\cA) \and d\chi_T := \prod_{f \in T}d\chi_f\in\Lambda(\cA).$$ 
For these definitions to make sense we need to choose an order on $E$; we do so in a way such that $e$ is the minimum element.
If $e\notin T$, then we similarly define $$v_T := \prod_{f \in T}v_f\in\OSbar(\cA).$$
For any $f\in E$, consider the map $\epsilon_{f}:\OS(\cA)\to\OSbar(\cA)$ given by the formula 
$$\epsilon_{f}(\rho) := \partial_\cA(u_f \rho) = \rho - u_f\partial_\cA(\rho).$$
This map has the property that $\epsilon_{f}(\rho) = \rho$ if and only if $\rho\in\OSbar(\cA)$, and $\epsilon_{f}(u_T) = \prod_{g\in T}(u_g-u_f)$.
In particular, if $e\notin T$, then $\epsilon_e(u_T) = v_T$.
Furthermore, if 
$T\in\cB_e$ (the collection of bases for $M_\cA/e$), then 
\begin{equation}\label{epsilon and the differentials}(\partial_e\circ \epsilon_{e})(u_T) = 
\partial_e(v_T) = (\epsilon_{e}\circ\partial_\cA)(u_T) = \partial_\cA(u_T).\end{equation}

The following lemma will be a key ingredient in both Proposition \ref{first inclusion} and Proposition \ref{second inclusion}.

\begin{lemma}\label{it is zero}
Suppose $\rho\in\OSbar^{r-1}(\cA)$.
Then $\partial_e(\rho)=0$ if and only if there exist scalars $\{c_T\mid T\in\cB_e\}$ such that
$$\rho =  \sum_{T\in\cB_e} c_T\, u_T \in \OSbar(\cA).$$
\end{lemma}

\begin{proof}
First assume that such scalars exist.  Since $\rho\in\OSbar^{r-1}(\cA)$, we have $\epsilon_e(\rho)=\rho$ and $\partial_\cA(\rho)=0$, thus
Equation \eqref{epsilon and the differentials} tells us that $$\partial_e(\rho) = (\partial_e\circ\epsilon_e)(\rho) = \partial_\cA(\rho) = 0.$$

Conversely, suppose that $\partial_e(\rho)=0$.  Since $\OSbar^{r-1}(\cA)$ is spanned by squarefree monomials in the $v$-variables 
indexed by elements of $\cB_e$, we can choose $\{c_T\mid T\in\cB_e\}$ such that
$$\rho =  \sum_{T\in\cB_e} c_T\, v_T.$$
Let $$\tau := \sum_{T\in\cB_e} c_T\, u_T,$$ so that $\epsilon_e(\tau) = \rho$, and therefore $(\partial_e\circ\epsilon_e)(\tau) = \partial_e(\rho) = 0$.  
Applying Equation \eqref{epsilon and the differentials} to $\tau$,
we have $$0 = (\partial_e\circ\epsilon_e)(\tau) = \partial_\cA(\tau).$$
This means that $\tau\in\OSbar^{r-1}(\cA)$, and therefore that $\rho = \epsilon_e(\tau)=\tau$.
\end{proof}

Given scalars $\{a_f\mid f\in T\}$, we write
$a_T :=\displaystyle \prod_{f \in T}a_f\in\F$, as in the proof of Lemma \ref{the hard part}.

\begin{lemma}\label{partial-zero-lemma}
  Suppose that $\alpha = \displaystyle\sum_{f \in E} a_f w_f \in L^\perp$. Then
  \[
    (\partial_{\cA} \otimes \id_{\det(\cA)})\left(\sum_{T \in {E \choose r-1}} a_{T}\, u_{T}\otimes d\chi_e d\chi_{T} \right) = 0.
  \]
\end{lemma}

\begin{proof}
We have 
$$(\partial_{\cA} \otimes \id_{\det(\cA)})\left(\sum_{T \in {E \choose r-1}} a_{T} \,
u_{T}\otimes d\chi_e d\chi_{T} \right)= \sum_{T \in {E \choose r-1}} \sum_{f 
\in T} a_{T}\,u_{T \setminus f} \otimes d\chi_e d\chi_{f} d\chi_{T \setminus f},$$
where the signs appearing in $\partial_\cA(u_T)$ are accounted for by the fact that $d\chi_{f} d\chi_{T \setminus f} = \pm d\chi_T$.
Reversing the order of the sums, we get
  \begin{align*}
(\partial_{\cA} \otimes \id_{\det(\cA)})\left(\sum_{T \in {E \choose r-1}} a_{T} \,
u_{T}\otimes d\chi_e d\chi_{T} \right) &= \sum_{f \in E} \sum_{S\in {E \choose 
              r-2}}a_{S\cup\{f\}}\, u_{S}\otimes d\chi_e d\chi_{f} 
              d\chi_{S}\\
                              &= -\left(\sum_{f \in E} a_f\otimes d\chi_f\right) 
                              \left(\sum_{S \in 
                              {E \choose r-2}} 
                              a_{S}\, u_{S}\otimes d\chi_e d\chi_{S}\right).
  \end{align*}
Since $\a\in L^\perp$, we have $$\sum_{f \in E} a_f\chi_f = 0.$$ Applying $d$, we see that the first factor vanishes.                              
\end{proof}

We are now ready to prove the first of our two inclusions.

\begin{proposition}\label{first inclusion}
We have $\im(\psi_{\cA,e})\subset\ker(\partial_e)\otimes\det(\cA)$.
\end{proposition}

\begin{proof}
Let $\alpha = \sum a_f w_f \in L^\perp$, and let $\sigma = \frac{\a^{r-1}}{(r-1)!}\in W(\cA)$.
The space $W(\cA)$ is spanned by elements of this form, so it is sufficient to prove that $\psi_{\cA,e}(\sigma\otimes w_e) \in\ker(\partial_e)\otimes\det(\cA).$
We have
\begin{eqnarray*}\psi_{\cA,e}(\sigma\otimes w_e) &=& (\partial_\cA\otimes\id_{\det(\cA)})(\chi_e\varphi_\cA(\sigma))\\
&=& (\partial_\cA\otimes\id_{\det(\cA)})\circ\xi_\cA(w_e\sigma)\\
&=& (\partial_\cA\otimes\id_{\det(\cA)})\big((u_e\otimes d\chi_e)\,\xi_\cA(\sigma)\big)\\
&=& \big((1\otimes d\chi_e)\,\xi_\cA(\sigma)\big) - (u_e\otimes 1)(\partial_\cA\otimes\id_{\det(\cA)})\big((1\otimes d\chi_e)\xi_\cA(\sigma)\big)\\
&=& \sum_{T \in {E \choose r-1}} a_{T}\, u_{T}\otimes d\chi_e d\chi_{T}- (u_e\otimes 1)(\partial_\cA\otimes\id_{\det(\cA)}) \sum_{T \in {E \choose r-1}} a_{T}\, u_{T}\otimes d\chi_e d\chi_{T}.
\end{eqnarray*}
By Lemma \ref{partial-zero-lemma}, the second half of this last expression vanishes, so in fact
$$\psi_{\cA,e}(\sigma\otimes w_e) = \sum_{T \in {E \choose r-1}} a_{T}\, u_{T}\otimes d\chi_e d\chi_{T}.$$
Fix a nonzero $\omega\in\det(\cA)$ and let $c_T\in\F$ be the unique scalar such that 
$a_T\, d\chi_e d\chi_{T} = c_T\,\omega$, so that we have
$$\psi_{\cA,e}(\sigma\otimes w_e) = \left(\sum_{T \in {E \choose r-1}} c_{T}\, u_{T}\right)\otimes \omega.$$
We observe that $d\chi_e d\chi_{T} = 0$ unless $T\in\cB_e$, so $c_T=0$ unless $T\in\cB_e$.
Thus, by Lemma \ref{it is zero}, $\psi_{\cA,e}(\sigma\otimes w_e)\in\ker(\partial_e)\otimes\det(\cA)$.
\end{proof}

We next turn our attention to proving the second inclusion.  
Recall that the wonderful $X_\cA$ is defined as an iterated blowup along intersections of hyperplanes, or equivalently flats of the matroid $M_\cA$.
Choose an ordering $F_1,\ldots,F_m$ on the set of proper flats of $M_\cA$
of rank $\geq 2$ that refines the partial order given by reverse inclusion.  That is, if $F_i\supset F_j$, we require that $i<j$.
We put $X_0 := \P(L)$, and we define $X_i$ to be the blowup of $X_{i-1}$ along the proper transform of $\P(H_{F_i})$, so that $X_m = X_\cA$.
(Note that we do not need to include flats of rank 1 in our list, because blowing up a divisor does nothing.)  The variety $X_i$ has two types of special divisors:  first,
for all $f\in E$, we have the proper transform of $\P(H_f)$, which we will call $P_{i,f}$.  Second, for all $j\leq i$, we have the proper transform of the exceptional
divisor that was created in the $j^\text{th}$ step, which we will call $Q_{i,j}$.  In particular, on the wonderful variety $X_m = X_\cA$, we have $P_{m,f} = D_{\cA,\overline{\{f\}}}$
and $Q_{m,j} = D_{\cA,F_j}$.  Let $\pi_i:X_i\to X_{i-1}$ be the blowup map.  
For any $\rho\in\OSbar^{r-1}(\cA)$, we write $\rho_0=\rho$ and $\rho_i = \pi_i^*\rho_{i-1}$.

For any $T\subset E$ and any element $f\in E$, let $$\wtf := \prod_{g\in T}(u_g-u_f)\in \OSbar(\cA).$$  In particular, if $f = e\notin T$, we have $\wtf = v_T$.
For any $i$, let $\etfi := (\wtf)_i$ be the pullback of $\wtf$ to $X_i$.  This is a meromorphic form with at worst simple poles, all of which occur at special
divisors of the form $Q_{i,j}$ or $P_{i,g}$ for some $g\in T\cup\{f\}$.  The following lemma gives us some control over the poles.

\begin{lemma}\label{not too many poles}
Suppose that $e\in F_i$, $f\notin F_i$, and $T\in\cB_e$.  Then $\etfi$ is regular at $Q_{i,i}$.
\end{lemma}

\begin{proof}
The divisors at which $\eta_{\,T\!,f,i-1}$ may have poles include $P_{i-1,g}$ for $g\in T\cup\{f\}$, as well as $Q_{i-1,k}$ for $k< i$.
By our choice of ordering on flats, we cannot have $F_k\subset F_i$ when $k<i$, so $Q_{i-1,k}$ cannot contain the proper transform of $\P(H_{F_i})$.
Thus the only divisors containing the blowup locus at which $\eta_{\,T\!,f,i-1}$ has poles are $P_{i-1,g}$ for $g\in T\cap F_i$.
Since $T\in\cB_e$, $T$ is an independent set whose closure does not contain $e$.  This means that $T\cap F_i$ is an independent set whose
closure does not contain $F_i$, so its cardinality is strictly smaller than $\rk F_i = \codim\P(H_{F_i})$.  The fact that $\etfi$ has no poles at the exceptional
divisor $Q_{i,i}$ now follows from \cite[Lemma 3.11]{braunerWondertopes2025}.
\end{proof}

\begin{proposition}\label{second inclusion}
We have $\ker(\partial_e)\subset\Reg_e(\cA)$.
\end{proposition}

\begin{proof}
If $r=1$, then $\ker(\partial_e) = \OSbar^0(\cA) = \Reg_e(\cA)$, and the proposition is trivial.
Thus we may assume that $r\geq 2$.
We will proceed by induction, showing that, if $\partial_e(\rho)=0$, then $\rho$ has no pole at $P_{i,e}$ or at $Q_{i,j}$ for any $j\leq i$ such that $e\in F_j$.
Taking $i=m$ will give us the statement that $\rho\in\Reg_e(\cA)$.

Let $\rho\in\OSbar^{r-1}(\cA)$ be given with $\partial_e(\rho)=0$.  
By Lemma \ref{it is zero}, we may write $$\rho = \sum_{T\in\cB_e} c_T\, u_T.$$
Since $r\geq 2$, there exists an element $f\in E\setminus\{e\}$ that is not parallel to $e$, and we have
$$\rho = \epsilon_f(\rho) = \sum_{T\in\cB_e} c_T\, \wtf.$$
Since $e\notin T\cup\{f\}$, $\wtf$ has no pole at $P_{0,e} = \P(H_e)$.  This establishes the base case, and it also implies that,
for all $i$, $\rho_i$ has no pole at $P_{i,e}$.

For the inductive step, assume that $\rho_{i-1}$ has no pole at $Q_{i-1,j}$ for any $j\leq i-1$ such that $e\in F_j$.  This implies that $\rho_i$
has no pole at $Q_{i,j}$ for any $j\leq i-1$ such that $e\in F_j$.  Thus it remains only to prove that, if $e\in F_i$, then $\rho_i$
has no pole at $Q_{i,i}$.  Choose $f\in E\setminus F_i$, and again write
$$\rho = \epsilon_f(\rho) = \sum_{T\in\cB_e} c_T\, \wtf,$$
so that 
$$\rho_i = \sum_{T\in\cB_e} c_T\, \etfi,$$
The fact that this has no pole at $Q_{i,i}$ follows from Lemma \ref{not too many poles}.
\end{proof}

\begin{remark}
Note that there is typically no single index $f\in E$ such that, for all proper flats $F$ containing $e$, $f\notin F$.  For this reason, we need to choose
different indices $f$ at different steps of the induction, which adds slightly to the complexity of the argument.  An alternative approach would have been
to embed $\OSbar(\cA)$ into $\OSbar(\tilde\cA)$, where $\tilde \cA$ is obtained from $\cA$ by adding a new generic hyperplane, and then we could always
take $f$ to be the index of the new hyperplane.
\end{remark}

Finally, it remains to prove that the space $\Reg_e(\cA)$ of forms that are regular at infinity has dimension equal to the $\b$-invariant of $\cA$.
To do this, we need to introduce two more geometric objects.  First, we define the divisor
$$D_e := \sum_{e \not\in F} D_{\cA,F}$$
on the wonderful variety $X_\cA$.  The element of the class group of $X_\cA$ represented by $D_e$ is equal to the class called 
$\beta$
in \cite{AHK}; in particular, it is independent of $e$.
It is immediate from the definition that the pullback $\pi_\cA^*$ identifies $\Reg_e(\cA)$ with $H^0(X_\cA, \omega_\cA(D_e))$, where $\omega_\cA$ is the
canonical bundle of $X_\cA$.

The {\bf projective reciprocal plane} is the variety $R_\cA := \Proj \OT(\cA)$.
There exists a resolution of singularities $p_\cA:X_\cA\to R_\cA$ along with an isomorphism 
$\O_{X_\cA}(D_e) \cong V_e^*\otimes p_\cA^*\O_{R_\cA}(1)$ given by multiplication by $w_e\otimes\chi_e^{-1}$ \cite[Section~1.5]{SemiSmall}.
The {\bf arrangement Schubert variety} $Y_\cA$ is defined as the closure of the vector space
$$L\subset V = \bigoplus_{e\in E} V_e$$ inside of the variety $$\prod_{e\in E}\P(V_e\oplus\F) = (\P^1)^E.$$
This variety was introduced by Ardila and Boocher \cite{ArBoo} and independently by Li \cite{BinglinLi}, 
and a key feature is that the open subset on which all $\P^1$ coordinates are nonzero
is isomorphic to the affine cone over $R_\cA$ \cite[Section 1.4]{ArBoo}.
The variety $Y_\cA$ is known to have rational singularities 
\cite[Theorem 1]{Brion} (see also \cite[Theorem 4.3]{bergetEquivariantKtheoryClasses2022} and \cite[Theorem 4.1]{CPII}), thus so does $R_\cA$.

\begin{proposition}\label{dimension}
  The dimension of $\Reg_e(\cA)$ is equal to $\beta(\cA)$. 
\end{proposition}

\begin{proof}
By Serre duality, the vector space $\Reg_e(\cA)\cong H^0(X_\cA, \omega_\cA(D_e))$ is dual to the vector space
$H^{r-1}(X_\cA, \O_{X_{\cA}}(-D_e))$.
Since $R_\cA$ has rational singularities, $p_\cA^*$ induces an isomorphism  
$$H^{r-1}(X_{\cA}, p_\cA^*\O_{R_\cA}(-1))\cong H^{r-1}(R_\cA, \O_{R_\cA}(-1)).$$  Combining this isomorphism, Serre duality, and the 
isomorphism $\O_{X_\cA}(D_e) \cong V_e^*\otimes p_\cA^*\O_{R_\cA}(1)$, we obtain the isomorphism
\begin{equation}\label{beta R}
\Reg_e(\cA)^*\cong V_e\otimes H^{r-1}(R_\cA, \O_{R_\cA}(-1)).\end{equation}

Consider the inclusion $\iota:L\to\OT^1(\cA)$ given by the formula $$\iota(x) = \sum_{e\in E}\langle x,\chi_e\rangle \chi_e^{-1}.$$
The algebra $\OT(\cA)$ is Cohen--Macaulay, with a basis for $L$ providing a linear system of parameters \cite[Proposition 7]{PS}.  The quotient
$\overline{\OT}(\cA)$ of $\OT(\cA)$ by the linear system of parameters
is called the {\bf reduced Orlik--Terao algebra}; it vanishes in degree greater than or equal to $r$, and $\dim\OTbar^{r-1}(\cA) = \beta(\cA)$.
By the last line of the proof of \cite[Theorem 4.4.3(a)]{brunsCohenMacaulayRings1993}, we have
$$\frac{1}{(1-t)^r}\sum_{k=0}^{r-1} t^k \dim\OTbar^k(\cA)
= (-1)^r \sum_{i\in\Z}\dim H_{\mathfrak{m}}^r(\OT(\cA))_i\, t^i,$$
where $\mathfrak{m}\subset\OT(\cA)$ is the graded maximal ideal.
Applying the transformation $t\mapsto t^{-1}$, we obtain the identity
$$\frac{t^r}{(1-t)^r}\sum_{k=0}^{r-1} t^{-k} \dim\OTbar^k(\cA)
= \sum_{i\in\Z}\dim H_{\mathfrak{m}}^r(\OT(\cA))_{-i}\, t^i.$$
Taking the coefficient of $t$ on both sides, we find that
$$\beta(\cA) = \dim\OTbar^{r-1}(\cA) = \dim H_{\mathfrak{m}}^r(\OT(\cA))_{-1}
= \dim H^{r-1}(R_\cA, \O_{R_\cA}(-1)).$$
Combining this identity with Equation \eqref{beta R} gives the desired equality.
\end{proof}

\begin{remark}\label{relation to CPII}
The equality $\dim\OTbar^{r-1}(\cA) = \dim H^{r-1}(R_\cA, \O_{R_\cA}(-1))$ derived in the proof of Proposition~\ref{dimension}
can be upgraded to a canonical isomorphism of vector spaces $$\OTbar^{r-1}(\cA)\otimes\det(\cA)\cong H^{r-1}(R_\cA, \O_{R_\cA}(-1)).$$  
Combining this with Theorem \ref{image} and Equation \eqref{beta R},
we obtain an isomorphism $W(\cA)^* \cong  \OTbar^{r-1}(\cA)$.  
It would be interesting to compare this isomorphism to the one appearing in \cite[Theorem~1.8]{CPII}.
\end{remark}

\begin{proof}[Proof of Theorem \ref{image}]
By Propositions \ref{first inclusion} and \ref{second inclusion}, we have
$$\im(\psi_{\cA,e})\subset \ker(\partial_e)\otimes\det(\cA)\subset\Reg_e(\cA)\otimes\det(\cA).$$
Since $\psi_{\cA,e}$ is injective, we have $\dim \im(\psi_{\cA,e}) = \dim\left(W(\cA)\otimes V_e^*\right) = \beta(\cA)$.
By Proposition \ref{dimension}, we also have $\dim \left(\Reg_e(\cA)\otimes\det(\cA)\right) = \beta(\cA)$.  Thus both inclusions are equalities.
\end{proof}

\bibliographystyle{amsalpha}
\bibliography{symplectic}

\end{document}